\documentclass[11pt]{amsart}
\usepackage[margin=2.7cm]{geometry}
\usepackage{amssymb,booktabs,mathtools}
\usepackage[colorlinks,allcolors=blue]{hyperref}
\newtheorem{theorem}{Theorem}[section]
\newtheorem{lemma}[theorem]{Lemma}
\newtheorem{proposition}[theorem]{Proposition}
\newtheorem{corollary}[theorem]{Corollary}
\newtheorem{conjecture}[theorem]{Conjecture}
\theoremstyle{definition}\newtheorem{example}[theorem]{Example}
\theoremstyle{remark}\newtheorem{remark}[theorem]{Remark}
\newtheorem*{thmA}{Theorem A (rank two)}
\newtheorem*{thmB}{Theorem B (criterion)}
\newtheorem*{thmC}{Theorem C (cases in higher rank)}
\newtheorem*{thmD}{Theorem D (rank three)}
\numberwithin{equation}{section}
\newcommand{\cO}{\mathcal O}\newcommand{\PP}{\mathbb P^1}
\newcommand{\bd}{\mathbf d}\newcommand{\be}{\mathbf e}\newcommand{\B}{\mathsf B}
\newcommand{\Aut}{\operatorname{Aut}}\newcommand{\End}{\operatorname{End}}
\newcommand{\Gm}{\mathbb G_m}\newcommand{\Tot}{\operatorname{Tot}}
\newcommand{\Spec}{\operatorname{Spec}}\newcommand{\Pic}{\operatorname{Pic}}
\begin{document}
\title[Invariant rings for twisted Higgs fields]{Invariant rings of automorphism groups acting on twisted Higgs fields on the projective line}
\author{Hossein Kheiri}
\date{January 4, 2027}
\subjclass[2020]{Primary 14D20; Secondary 13A50, 14H60, 14L24, 14L30}
\keywords{twisted Higgs bundle, non-reductive group, invariant ring, Hitchin map, splitting locus, spectral curve}
\begin{abstract}
Let $E$ be a vector bundle on the projective line over an algebraically closed field of characteristic zero.
The group $\Aut(E)/\Gm$, which is in general not reductive, acts on the space of $\cO(\ell)$-twisted Higgs
fields on $E$. We ask when its ring of invariants is generated by the coefficients of the characteristic
polynomial, that is, equals the ring of functions on the Hitchin base. We conjecture that this holds whenever
the degrees of the summands of $E$ are distinct and consecutive ones differ by at most $\ell$. We prove the
conjecture in rank two, where we also describe the quotient of the stable locus and its Hitchin map, and in
rank three, without any condition on the degree of $E$. In higher rank and coprime degree, under a
codimension condition, the invariant ring is a normal domain, finite over the ring of functions on the Hitchin
base, and the two coincide exactly when the splitting locus on a general spectral curve is connected. We
verify the conjecture in every rank for an explicit family of types and in further cases.
\end{abstract}
\maketitle
\setcounter{tocdepth}{1}\tableofcontents

\section{Introduction}
Let $E=\bigoplus_{i=1}^r\cO(d_i)$, $d_1\le\dots\le d_r$, be a vector bundle on $\PP$ and let $\ell\ge1$. The
group $G_\bd=\Aut(E)/\Gm$ acts by conjugation on the vector space $V_\bd=H^0(\End E(\ell))$ of
$\cO(\ell)$-twisted Higgs fields. The coefficients of the characteristic polynomial are invariant; they define
a map $\chi\colon V_\bd\to\B=\bigoplus_{j=1}^rH^0(\cO(j\ell))$, the Hitchin base. Since $G_\bd$ is not
reductive unless all $d_i$ are equal, even the finite generation of $k[V_\bd]^{G_\bd}$ is not automatic. We
study the following statement.
\begin{conjecture}\label{conj}
If $d_{i+1}-d_i\le\ell$ and the $d_i$ are pairwise distinct, then $k[V_\bd]^{G_\bd}=k[\B]$.
\end{conjecture}
\subsection*{Main results} Condition (C), defined in Section \ref{sec:prelim}, requires that the more
unbalanced splitting strata have codimension at least two larger than that of $E$.
\begin{thmA}
Let $r=2$ and $0<\delta=d_2-d_1\le\ell$. The stable fields have a smooth quasi-projective geometric quotient by
$G_\bd$, whose Hitchin map is proper if and only if $\ell-\delta\le1$, and $k[V_\bd]^{G_\bd}=k[\B]$.
\end{thmA}
See Theorems \ref{quot} and \ref{ranktwo} and Proposition \ref{proper}.
\begin{thmB}
Let $d_{i+1}-d_i\le\ell$, let $\deg E$ be prime to $r$, and assume {\rm(C)}. Then $k[V_\bd]^{G_\bd}$ is a finite
$k[\B]$-algebra which is a normal domain. It equals $k[\B]$ if and only if the locus of line bundles $L$ on a
general spectral curve with $\pi_*L\cong E$ is connected. If it does not, the Hitchin map on the stratum of
$E$ has a divisor of critical points.
\end{thmB}
See Theorem \ref{finite}, Proposition \ref{crit} and Theorem \ref{critdiv}.
\begin{thmC}
Let $\deg E$ be prime to $r$. Then $k[V_\bd]^{G_\bd}=k[\B]$ in each of the following cases:
{\rm(a)} $\bd=(0,\ell-1,2\ell-1,\dots,(r-1)\ell-1)$ with $\ell\ge2$; {\rm(b)} $E$ satisfies the hypotheses of
Theorem \ref{sym} or \ref{incidence}; {\rm(c)} $E$ is balanced, that is, $d_r-d_1\le1$ (here the degrees need not
be distinct; this case is essentially classical).
\end{thmC}
See Theorems \ref{family}, \ref{sym} and \ref{incidence} and Proposition \ref{balanced}.
\begin{thmD}
Let $r=3$, $d_1<d_2<d_3$ and $d_{i+1}-d_i\le\ell$. Then $k[V_\bd]^{G_\bd}=k[\B]$. No condition on $\deg E$ and no
condition {\rm(C)} is needed. In particular Conjecture \ref{conj} holds in rank three.
\end{thmD}
See Theorems \ref{small} and \ref{large}.
\subsection*{Idea of the proofs} In higher rank, the stratum of $E$ in the moduli space of stable twisted pairs
is identified with the quotient of the stable locus of $V_\bd$ by $G_\bd$. Under (C) the normalisation of the
closure of the stratum differs from it in codimension at least two; Hartogs' theorem and the properness of the
Hitchin map then turn the equality with $k[\B]$ into a connectedness statement. In rank three we work with the
general spectral curve directly. For $d_3-d_1\le\ell$ the splitting locus has a boundary of codimension two,
by the classification of splitting loci on trigonal curves \cite{La2}. For $d_3-d_1>\ell$ we parametrise the
splitting locus by an open subset of a product of two symmetric powers of the curve. A function on it must
vanish to high order along the locus of divisors containing a whole fibre, and this contradicts its degree on
curves covering the boundary.
\subsection*{Relation to earlier work} The Hitchin fibration for twisted Higgs bundles on $\PP$ is studied in
detail by Rayan \cite{Ra11,Ra13,Ra}. The following facts used below are taken from there: the splitting-gap
criterion \cite[Proposition 2.1]{Ra}, the codimension of the splitting strata \cite[Proposition 5.1]{Ra}, the
description of spectral line bundles with a section by relative Hilbert schemes and symmetric products
\cite[Theorem 7.1 and Proposition 7.2]{Ra}, and, in rank two and odd degree, the stability criterion, the
description of splitting loci of smooth fibres by symmetric products, and the quotient of the stable
trace-free matrices \cite[Theorem 9.1 and Proposition 9.2]{Ra}. The underlying description of hyperelliptic
divisors by polynomial matrices is due to Mumford \cite{Mu} and Beauville \cite{Be}; see also \cite{Va,IKY}.
Splitting loci of line bundles on covers of $\PP$ are the subject of Hurwitz--Brill--Noether theory \cite{La};
for trigonal curves they are completely described in \cite{La2}. For spectral curves, their dimensions and
non-emptiness are due to Larson--Vemulapalli \cite{LV} and, for the dimensions, also to Nollau \cite{No}; the
presentation of universal splitting loci as quotients of spaces of matrices rests on Wood's parametrisation
\cite{Wo,LV}. The references \cite{Ra} and \cite{LV} are preprints at the time of writing; Lemma \ref{rayan} and
the non-emptiness statements used in higher rank depend on them.
Theorem D does not depend on either preprint: apart from standard facts on symmetric products \cite{ACGH}, its
external inputs are \cite{BNR} and, for $d_3-d_1\le\ell$ only, \cite{La2}.

Quotients of spaces of polynomials by non-reductive groups also occur for argyle quivers \cite{RS}. A general
theory for graded unipotent groups is developed in \cite{BDHK}, and it has been applied to strata of the stack
of Higgs bundles in \cite{BHK,Ham}.

To the best of our knowledge, the following have not appeared in this form: the rank-two quotient treated
uniformly in both parities of $\delta$ together with its invariant ring (for odd $\delta$ the quotient is
\cite[Proposition 9.2]{Ra}); Theorems B, C and D, which build on the geometry established in
\cite{Ni,Ra,LV,La2}; and the computations of Section \ref{sec:comp}.
\subsection*{Conventions} Throughout, $k$ is an algebraically closed field of characteristic zero. Results
quoted from \cite{Ra} which are stated there over $\mathbb C$ concern varieties and morphisms of finite type
defined over $\mathbb Q$, and hold over $k$ by the Lefschetz principle.

\section{Preliminaries}\label{sec:prelim}
\subsection{Notation} For $n\in\mathbb Z$ put $H_n=H^0(\PP,\cO(n))$. Let $r\ge2$, $\bd=(d_1\le\dots\le d_r)$,
$|\bd|=\sum d_i$, $E_\bd=\bigoplus\cO(d_i)$, and let $V_\bd,G_\bd,\chi,\B$ be as in the introduction. The type
$\bd$ is \emph{admissible} if $d_{i+1}-d_i\le\ell$ for all $i$; these are the types carrying semistable fields
\cite[Proposition 2.1]{Ra}. Put $c_\ell(\bd)=\sum_{i<j}\min\{\ell,\max(d_j-d_i-1,0)\}$. Write $\be\prec\bd$ if
$\be\ne\bd$, $|\be|=|\bd|$ and $e_1+\dots+e_i\le d_1+\dots+d_i$ for all $i$. Consider the condition
\smallskip

\noindent {\rm(C)} $c_\ell(\be)\ge c_\ell(\bd)+2$ for every admissible $\be\prec\bd$.
\subsection{Stability in rank two} Stability of twisted pairs is understood in the sense of \cite{Ni}. Let
$E=\cO(a)\oplus\cO(b)$ with $\delta=a-b>0$, and write $\phi=\left(\begin{smallmatrix}p&q\\r&s\end{smallmatrix}\right)$,
where $r\in H^0(\cO(\ell-\delta))$ is the component from the summand $\cO(a)$ of larger degree to
$\cO(b+\ell)$. The following is well known \cite{Ra13,Ra}.
\begin{lemma}\label{stab}
The pair $(E,\phi)$ is stable if and only if it is semistable, if and only if $r\ne0$. Such fields exist if and
only if $\ell\ge\delta$.
\end{lemma}
\begin{proof}
It suffices to test invariant saturated line subbundles $F$. If $\deg F>b$ then $F$ maps trivially to $\cO(b)$,
so $F=\cO(a)$, which is invariant exactly when $r=0$. All other line subbundles have degree $\le b<\mu(E)$.
Finally $r\in H_{\ell-\delta}$.
\end{proof}

\section{The quotient of the stable locus in rank two}
In this section $r=2$, $E=\cO(a)\oplus\cO(b)$ and $\ell\ge\delta=a-b>0$. A field is
$\phi=\left(\begin{smallmatrix}p&q\\r&s\end{smallmatrix}\right)$ with $p,s\in H_\ell$, $q\in H_{\ell+\delta}$,
$r\in H_{\ell-\delta}$, and by Lemma \ref{stab} the stable locus is $X^s=\{r\ne0\}$, open in the affine space
$V_\bd=H^0(\End E(\ell))$ of dimension $4\ell+4$. Here $r\ne0$ may have zeros on $\PP$. The group
$G_E=\Aut(E)/\Gm\cong H_\delta\rtimes\Gm$, of dimension $\delta+2$, consists of
$g(h,t)=\left(\begin{smallmatrix}1&h\\0&t\end{smallmatrix}\right)$, and $g\phi g^{-1}$ has entries
\[p'=p+hr,\quad q'=t^{-1}\big(q-h(p-s)-h^2r\big),\quad r'=tr,\quad s'=s-hr.\]
Thus $x=p-s$ becomes $x+2hr$, while $\tau=p+s$ and $\Delta=x^2+4rq$ are invariant. Let
$P=\mathbb P(H_{\ell-\delta})$. Multiplication by $r$ gives subbundle inclusions
$\cO_P(-1)\otimes H_\delta\hookrightarrow H_\ell\otimes\cO_P$ and
$\cO_P(-1)\otimes H_{\ell+\delta}\hookrightarrow H_{2\ell}\otimes\cO_P$ with cokernels $Q$ and $R$. Since
$(x+rh)^2-x^2=r(2hx+rh^2)$, the rule $([r],\bar x)\mapsto x^2 \bmod rH_{\ell+\delta}$ is a morphism
$\Tot Q\to\Tot R$. Let
$Z=\{([r],\bar x,\tau,\Delta):\Delta\equiv x^2\pmod{rH_{\ell+\delta}}\}$, the corresponding fibre product over
$\Tot R$. For odd $\delta$ the trace-free part of the next theorem is \cite[Proposition 9.2]{Ra}, and the normal
form behind it is the Mumford representation \cite{Mu,Be,IKY}; the argument below is of the same nature and does
not depend on parity.
\begin{theorem}[cf. {\cite[Proposition 9.2]{Ra}}]\label{quot}
The map $\pi\colon X^s\to Z$, $(p,q,r,s)\mapsto([r],p-s\bmod rH_\delta,p+s,(p-s)^2+4rq)$, is a Zariski-locally
trivial principal $G_E$-bundle. Hence $Z=X^s/G_E$ is a geometric quotient, smooth, quasi-projective, of
dimension $4\ell+2-\delta$.
\end{theorem}
\begin{proof}
$\pi$ is invariant. Cover $P$ by opens $U$ with a generator $r$ of $\cO_P(-1)$ and a lift $\bar x\mapsto x$.
Over $Z_U$ we have $\Delta-x^2\in rH_{\ell+\delta}$, so there is a unique regular $q$ with $4rq=\Delta-x^2$, and
$\lambda=\big(\tfrac{\tau+x}2,q,r,\tfrac{\tau-x}2\big)$ is a section of $\pi$. Let $\phi'$ be a $T$-point over
$Z_U$ and $\phi=\lambda(\pi(\phi'))$. There are a unique unit $t$ with $r'=tr$ and a unique
$h\in H_\delta\otimes\cO_T$ with $x'-x=2hr$; invariance of $\tau,\Delta$ gives $\phi'=g(h,t)\cdot\phi$. These
are identities of sections of vector bundles, so they hold over non-reduced $T$. Finally
$Z\to\Tot Q\times H_\ell$ is a torsor under the pull-back of $\cO_P(-1)\otimes H_{\ell+\delta}$, and
$\dim Z=(\ell-\delta)+(\ell-\delta)+(\ell+1)+(\ell+\delta+1)=4\ell+2-\delta$.
\end{proof}
Since $\Aut E\cong\Gm\times G_E$ with scalars acting trivially, $[X^s/\Aut E]\cong Z\times B\Gm$.
\subsection{The Hitchin map} Let $\kappa=(\tau,\Delta)\colon Z\to H_\ell\times H_{2\ell}$. As $\operatorname{tr}\phi=\tau$
and $\det\phi=(\tau^2-\Delta)/4$, it records the characteristic polynomial. Its fibre consists of $[r]\in P$
and a square root $\bar x$ of $\Delta$ modulo $r$. Assume that $\Delta$ has $2\ell$ distinct zeros and let
$Y=\{y^2=\Delta\}\subset\Tot\cO(\ell)$, a smooth curve of genus $g=\ell-1$ with double cover
$\varpi\colon Y\to\PP$. Put $n=\ell-\delta\le g$.
\begin{lemma}[for odd $\delta$ see {\cite[Theorem 9.1]{Ra}}]\label{fibre}
Let $\ell\ge\delta>0$ and let $\Delta$ have $2\ell$ distinct zeros. The fibre $F=\kappa^{-1}(\tau,\Delta)$ is the
open subscheme $Y^{(n)}\setminus\Sigma$ of the symmetric product, where $\Sigma$ is the set of divisors
containing a fibre of $\varpi$. It satisfies $\Gamma(F,\cO_F)=k$.
\end{lemma}
\begin{proof}
A point $([r],\bar x)$ determines $\xi=\{y=x\}$ of length $n$ over the zeros of $r$. Conversely, if $\xi$ has
length $n$ and $\varpi|_\xi$ is a closed immersion, its image is $Z(r)$ for a unique $[r]$, and $y|_\xi$ is a
section of $\cO_{Z(r)}(\ell)$ squaring to $\Delta$; as $H^1(\cO(\delta))=0$ it lifts to $H_\ell$, uniquely
modulo $rH_\delta$. Both constructions are compatible with base change, so they identify the two functors of
points (Mumford representation \cite{Mu,Be,Va}). If $n\le1$ then $F=Y^{(n)}$ is projective. Let $n\ge2$. Then
$\Sigma$ is the locus of divisors moving in a positive-dimensional linear system; it is a divisor in $Y^{(n)}$,
but its image in $\Pic^n(Y)$ has dimension $n-2$ \cite{ACGH}. Let $Y^{(n)}\to\widehat Y\to\Pic^n(Y)$ be the
Stein factorisation of the Abel--Jacobi map. Then $\widehat Y$ is normal and projective,
$Y^{(n)}\to\widehat Y$ is birational and maps $F$ isomorphically onto the complement of the image of $\Sigma$
(Zariski's main theorem), and that image has codimension $2$ in $\widehat Y$. By normality
$\Gamma(F,\cO_F)=\Gamma(\widehat Y,\cO_{\widehat Y})=k$.
\end{proof}
When $\ell=\delta+1$ the quotient has a very concrete form. Let
$S=\{(x,y,\Delta):y^2=\Delta(x)\}\subset\Tot\cO_{\PP}(\ell)\times H_{2\ell}$ be the universal spectral curve.
\begin{proposition}\label{univ}
If $\ell=\delta+1$ then $Z\cong H_\ell\times S$ over $H_\ell\times H_{2\ell}$.
\end{proposition}
\begin{proof}
Here $P=\mathbb P(H_1)\cong\PP$, a line $[r]$ being determined by the zero $x$ of $r$. Evaluation at $x$
identifies $Q$ with $\cO_{\PP}(\ell)$ and $R$ with $\cO_{\PP}(2\ell)$, since its kernels on $H_\ell$ and
$H_{2\ell}$ are $rH_\delta$ and $rH_{\ell+\delta}$ for dimension reasons; under these identifications the map
$\Tot Q\to\Tot R$ becomes the squaring map $y\mapsto y^2$. Hence $Z$ consists of $(x,y,\tau,\Delta)$ with
$y^2=\Delta(x)$.
\end{proof}
For odd $\delta$ and trace-free fields this is the case $n=1$ of \cite[Proposition 9.2]{Ra}; the case $\ell=2$ is
\cite[Proposition 9.3]{Ra} and goes back to the description of odd-degree co-Higgs bundles in \cite{Ra13}.
\begin{proposition}\label{proper}
$\kappa$ is an isomorphism if $\ell=\delta$, is projective if $\ell=\delta+1$, and is not proper if
$\ell\ge\delta+2$. For $\ell>\delta$ the variety $Z$ is not affine.
\end{proposition}
\begin{proof}
If $\ell=\delta$ then $P$ is a point and $Q=R=0$. If $\ell=\delta+1$ use Proposition \ref{univ}: $S$ is finite
over $\PP\times H_{2\ell}$. If $\ell\ge\delta+2$, a general fibre is $Y^{(n)}\setminus\Sigma$ with $n\ge2$ and
$\Sigma\ne\emptyset$, hence not complete. Finally, for $\ell>\delta$, $X^s$ is the complement in an affine space
of a linear subspace of codimension $\dim H_{\ell-\delta}\ge2$, so it is not affine; as $\pi$ is an affine
morphism, neither is $Z$.
\end{proof}
For $\ell=\delta$ the isomorphism $Z\cong H_\ell\times H_{2\ell}$ is realised by companion matrices, that is, by
the Hitchin section \cite{Hit92}; compare \cite[Proposition 7.4]{Ra}.
\subsection{Invariant functions}
\begin{theorem}\label{ranktwo}
For all $\ell\ge\delta>0$, $k[V_\bd]^{G_E}=k[X^s]^{G_E}=k[\tau,\Delta]$, a polynomial ring in $3\ell+2$
variables (the coefficients of $\tau\in H_\ell$ and $\Delta\in H_{2\ell}$).
\end{theorem}
\begin{proof}
Since $\tau,\Delta$ are invariant polynomials and $k[V_\bd]^{G_E}\subset k[X^s]^{G_E}=\Gamma(Z,\cO_Z)$, it
suffices to show that each $f\in\Gamma(Z,\cO_Z)$ is a polynomial in $(\tau,\Delta)$. Let
$K=k(H_\ell\times H_{2\ell})$ and let $Z_K$ be the generic fibre of $\kappa$. The discriminant of the generic
$\Delta$ is non-zero, so Lemma \ref{fibre}, applied over $\bar K$, gives $\Gamma(Z_{\bar K},\cO)=\bar K$, and
hence $\Gamma(Z_K,\cO)=K$ by flat base change. Therefore $f=\kappa^*\psi$ with $\psi\in K$. Moreover $\kappa$
is surjective: if $\Delta\ne0$ choose $r$ with simple zeros where $\Delta\ne0$ and take square roots; if
$\Delta=0$ take $x=0$. Write $\psi=\alpha/\beta$ in lowest terms. If $\beta$ were not constant, pick a point
with $\beta=0$, $\alpha\ne0$ and $z\in Z$ over it; then $f\cdot\kappa^*\beta=\kappa^*\alpha$ gives
$0=\alpha(\kappa(z))\ne0$.
\end{proof}
For odd $\delta$, Theorem \ref{ranktwo} can alternatively be deduced from Proposition \ref{crit}, since the
relevant splitting loci are irreducible \cite[Theorem 9.1]{Ra}; the proof above has no parity restriction. Thus
the invariant ring is finitely generated although $G_E$ is not reductive, $Z\to\Spec k[X^s]^{G_E}$ is the
Hitchin map, and its general fibres have dimension $\ell-\delta$: for $\ell>\delta$ polynomial invariants do not
separate general orbits.
\begin{example}
Let $(\delta,\ell)=(1,2)$, $r=u+zv$, $x=x_0u^2+x_1uv+x_2v^2$. Then $\xi=x(-z,1)=x_0z^2-x_1z+x_2$ is a rational
invariant with $\xi^2=\Delta(-z,1)$. By Proposition \ref{univ}, the general fibre of $\kappa$ is this genus-one
curve, and $k(X^s)^{G_E}=k(\tau,\Delta,z)\big(\sqrt{\Delta(-z,1)}\big)$ has transcendence degree $9$, while
$k[X^s]^{G_E}$ has transcendence degree $8$.
\end{example}
\begin{remark}[A direct proof when $\ell=\delta+1$]
Let $\mathrm{pr}\colon S\to H_{2\ell}$ be the projection. The curve $S$ is finite over $\PP\times H_{2\ell}$ with
structure sheaf $\cO\oplus\cO(-\ell)$ along $\PP$, so $\mathrm{pr}_*\cO_S=\cO_{H_{2\ell}}$, including over
singular and non-reduced spectral curves. By Proposition \ref{univ}, $\Gamma(Z,\cO_Z)=k[\tau,\Delta]$, without
using Lemma \ref{fibre}.
\end{remark}
\begin{remark}
The moduli space of stable $\cO(\ell)$-twisted pairs of rank two has dimension $4\ell+1$ \cite{Ni}, and
$4\ell+1-\dim Z=\delta-1=h^1(\End E)$, the expected codimension of the splitting type.
\end{remark}
\begin{remark}[Non-reductive GIT]
The unipotent radical of $G_E$ is positively graded, the setting of \cite{BDHK,BHK,Ham}. Let $\theta$ be a
non-trivial character of $G_E$, that is, a non-zero power of $t$, and suppose that
$\bigoplus_{m\ge0}k[V_\bd]^{\theta^m}$, the ring of semi-invariants, is finitely generated. Its Proj is
projective over $\Spec k[\tau,\Delta]$. By Proposition \ref{proper} it therefore cannot be isomorphic to $Z$
over the base when $\ell\ge\delta+2$. For $\ell=\delta+1$ and $\theta(g(h,t))=t$, on the other hand, the ring of
semi-invariants is finitely generated and its Proj is $Z$. Indeed, $V_\bd\setminus X^s=\{r=0\}$ has codimension
$\dim H_1=2$, so $k[V_\bd]^{\theta^m}=k[X^s]^{\theta^m}$. A linear form $\lambda$ on $H_1$ is a section of
$\cO_P(1)$, and $\lambda(r)$ is a semi-invariant of weight one; hence, by Theorem \ref{quot},
$k[X^s]^{\theta^m}=\Gamma(Z,\rho^*\cO_P(m))$, where $\rho\colon Z\to P$. By Proposition \ref{univ}, $Z$ is finite
over $P\times H_\ell\times H_{2\ell}$, so $\rho^*\cO_P(1)$ is ample relative to the affine base
$H_\ell\times H_{2\ell}$. A scheme projective over an affine base is the Proj of the section ring of a
relatively ample line bundle, and that ring is finitely generated.
\end{remark}

\section{The criterion in higher rank}
In this section we assume $\bd$ admissible and $|\bd|$ prime to $r$, so that semistability equals stability. The
first lemma collects results of Rayan.
\begin{lemma}[{\cite[Propositions 2.1 and 5.1]{Ra}}]\label{rayan}
If $\bd$ is admissible, the stable locus $V_\bd^s$ is non-empty, $G_\bd$ acts freely on it, and
$\dim V_\bd^s-\dim G_\bd=r^2\ell+1-c_\ell(\bd)$.
\end{lemma}
\begin{proof}
For the reader's convenience we recall the argument. Choose a field whose only non-zero entries are non-zero
sections $\phi_{j-1,j}\in H^0(\cO(\ell-(d_j-d_{j-1})))$. It is generically a regular nilpotent, so its non-zero
invariant saturated subbundles are $\bigoplus_{i\le k}\cO(d_i)$, of slope smaller than $\mu(E_\bd)$ for $k<r$.
Freeness holds since stable pairs have only scalar automorphisms. By Riemann--Roch,
\[h^0(\End E_\bd(\ell))-h^0(\End E_\bd)+1=r^2\ell+1-\big(h^1(\End E_\bd)-h^1(\End E_\bd(\ell))\big),\]
and the bracket equals $c_\ell(\bd)$.
\end{proof}
\begin{corollary}
In rank three with $d_1<d_2<d_3$ admissible, coprime degree and $\Delta_{13}=d_3-d_1\le\ell+1$, the quotient
$V_\bd^s/G_\bd$ has dimension $9\ell+4-2\Delta_{13}$. If $\Delta_{13}>\ell+1$, its dimension is
$8\ell+3-\Delta_{13}$.
\end{corollary}
Let $M$ be the moduli space of stable $\cO(\ell)$-twisted pairs of rank $r$ and degree $|\bd|$, and
$h\colon M\to\B$ the Hitchin map. Then $M$ is smooth of dimension $r^2\ell+1$ and $h$ is proper
\cite{Ni}, \cite[Section 5]{Ra}. Let $\Sigma_\bd\subset M$ be the locally closed subset of pairs with underlying
bundle $E_\bd$, with its reduced structure.
\begin{lemma}\label{strat}
If $\bd$ is admissible, then $V_\bd^s/G_\bd\cong\Sigma_\bd$. In particular $\Sigma_\bd$ is smooth of codimension
$c_\ell(\bd)$.
\end{lemma}
\begin{proof}
Let $\mathcal M$ be the stack of stable pairs, a $\Gm$-gerbe over $M$, and
$\widetilde\Sigma_\bd\subset\mathcal M$ the reduced substack lying over $\Sigma_\bd$. Since $V_\bd^s$ is smooth,
the tautological pair gives a morphism $\Psi\colon[V_\bd^s/\Aut(E_\bd)]\to\widetilde\Sigma_\bd$. It is fully
faithful: isomorphisms between the pairs $(E_\bd,\phi)$ and $(E_\bd,\phi')$ over $T$ are the elements of
$\Aut(E_\bd)(T)$ carrying $\phi$ to $\phi'$. Let $(E,\Phi)$ be a pair over a reduced scheme $T$ with all fibres
of type $\bd$. The dimension of $\mathrm{Hom}(E_\bd,E_t)$ is constant, so by Grauert's theorem a fibrewise
isomorphism lifts locally on $T$, and $E$ is locally the pull-back of $E_\bd$. Applying this on a smooth atlas
of $\widetilde\Sigma_\bd$ shows that $\Psi$ is essentially surjective smooth-locally; since $\Psi$ is fully
faithful, descent gives an inverse. Hence $\Psi$ is an isomorphism. The scalars $\Gm$ act trivially on
$V_\bd^s$ and $G_\bd=\Aut(E_\bd)/\Gm$ acts freely, so passing to rigidifications gives
$V_\bd^s/G_\bd\cong\Sigma_\bd$. The dimension is given by Lemma \ref{rayan}.
\end{proof}
For a fixed smooth spectral curve the analogous statement is \cite[Proposition 4.1]{Ra}; for the universal
family of smooth spectral curves it is \cite[Lemma 2.7]{LV}, based on \cite{Wo}.
\begin{theorem}\label{finite}
If $\bd$ is admissible and satisfies {\rm(C)}, then $k[V_\bd]^{G_\bd}$ is a finite module over $k[\B]$, acting
through the characteristic coefficients. In particular it is finitely generated.
\end{theorem}
\begin{proof}
Let $\nu\colon N\to\overline{\Sigma_\bd}$ be the normalisation of the closure of $\Sigma_\bd$ in $M$, and put
$U=V_\bd^s/G_\bd$. By Lemma \ref{strat}, $U\cong\Sigma_\bd$ is smooth, so $\nu^{-1}(\Sigma_\bd)\cong U$. By
semicontinuity $\overline{\Sigma_\bd}\setminus\Sigma_\bd$ lies in the union of the finitely many $\Sigma_\be$
with $\be\prec\bd$ admissible. By Lemma \ref{strat} and (C) it has codimension at least two in
$\overline{\Sigma_\bd}$; since $\nu$ is finite, so does $N\setminus U$ in $N$. The variety $N$ is irreducible,
since $V_\bd^s$ is. By normality $k[V_\bd]^{G_\bd}\subset k[V_\bd^s]^{G_\bd}=\Gamma(U,\cO)=\Gamma(N,\cO)$. Since
$h\circ\nu$ is proper, $\Gamma(N,\cO)$ is a finite $k[\B]$-module, and so is its submodule.
\end{proof}
\subsection{A criterion for the invariant ring}
\begin{proposition}\label{crit}
If {\rm(C)} holds, then $k[V_\bd]^{G_\bd}=\Gamma(N,\cO_N)=k[\B']$, where $\B'\to\B$ is the Stein factorisation
of $N\to\B$, a finite morphism of normal varieties whose degree is the number of geometric components of the
general fibre of $\Sigma_\bd\to\B$. In particular $k[V_\bd]^{G_\bd}=k[\B]$ if and only if this general fibre is
geometrically connected.
\end{proposition}
\begin{proof}
By the proof of Theorem \ref{finite}, $k[V_\bd]^{G_\bd}\subset k[V_\bd^s]^{G_\bd}=\Gamma(N,\cO)$, and
$\Gamma(N,\cO)$ is a finite $k[\B]$-algebra. Conversely, let $f\in\Gamma(N,\cO)$. It is a rational function on
$V_\bd$, regular on $V_\bd^s$, and integral over $k[\B]\to k[V_\bd]$. Since $k[V_\bd]$ is integrally closed,
$f\in k[V_\bd]$, and $f$ is invariant. Hence $k[V_\bd]^{G_\bd}=\Gamma(N,\cO)$; it is a normal domain, namely
$k[\B']$ with $\B'=\Spec\Gamma(N,\cO)$. By \cite[Theorem 1.5]{LV} the morphism $\Sigma_\bd\to\B$ is dominant.
The morphism $N\to\B'$ has connected fibres, so the degree of $\B'\to\B$ is the number of irreducible components
of the geometric generic fibre of $N$. These components are permuted transitively by the Galois group and the
dense open set $\Sigma_\bd\subset N$ is defined over the base, so each of them meets it. Finally, a finite
birational extension of the normal ring $k[\B]$ is trivial.
\end{proof}
\begin{remark}\label{mono}
The connectedness in Proposition \ref{crit} is not automatic. The universal splitting locus over all smooth
spectral curves is irreducible \cite[Corollary 2.8]{LV}, but this does not imply that its general fibre over
$\B$ is connected: components may be permuted by monodromy \cite[Remark 2.9]{LV}. In rank three, however, the
general fibre is irreducible for all admissible types with distinct entries (Section \ref{sec:three}). Thus
Conjecture \ref{conj} is, for types satisfying (C), equivalent to a connectedness statement about splitting
loci of general spectral curves, in the sense of Hurwitz--Brill--Noether theory \cite{La,LV}.
\end{remark}
\begin{remark}
If the $d_i$ are distinct, the fibre dimension $g-c_\ell(\bd)$, where $g$ is the genus of the spectral curve,
vanishes only if $d_{i+1}-d_i=\ell$ for all $i$: indeed $g+r-1=\ell\binom r2$, each of the $r-1$ adjacent pairs
contributes at most $\ell-1$ to $c_\ell(\bd)$ and every other pair at most $\ell$. Then
$|\bd|=rd_1+\ell\binom r2$, which is prime to $r$ only if $r=2$ and $\ell$ is odd. So for $r\ge3$ and coprime
degree the general fibre of $\Sigma_\bd$ has positive dimension.
\end{remark}
\subsection{A criterion in terms of critical divisors} Let $\mathrm{Crit}_\bd\subset V_\bd$ be the closed set
of $\phi$ at which $d\chi_\phi$ is not surjective. On $V_\bd^s$ one has $\chi=h\circ q$, where
$q\colon V_\bd^s\to\Sigma_\bd$ is the quotient map; since $q$ is smooth and surjective,
$\mathrm{Crit}_\bd\cap V_\bd^s$ is the preimage of the set of critical points of $h|_{\Sigma_\bd}$.
\begin{theorem}\label{critdiv}
Let $\bd$ be admissible with $|\bd|$ prime to $r$ and satisfy {\rm(C)}. If $\mathrm{Crit}_\bd\cap V_\bd^s$
contains no prime divisor of $V_\bd^s$, then $k[V_\bd]^{G_\bd}=k[\B]$.
\end{theorem}
\begin{proof}
By Proposition \ref{crit}, $k[V_\bd]^{G_\bd}=k[\B']$, where $\pi'\colon\B'\to\B$ is a finite surjective morphism
from a normal variety. Suppose that $\B'\ne\B$, so that $\deg\pi'>1$. The base $\B$ is an affine space over a
field of characteristic zero, hence smooth and simply connected. By the Zariski--Nagata purity theorem
\cite{Za,Na}, $\pi'$ is therefore ramified along a prime divisor: there are prime divisors $Q\subset\B$ and
$Q'\subset\B'$ over $Q$ with ramification index $e\ge2$. Let $u$ be a generator of the ideal of $Q$. Let
$\pi_N\colon N\to\B'$ be the structure morphism; it is proper and surjective. Every component of every
non-empty fibre of $\pi_N$ has dimension at least $\dim N-\dim\B'$, so some component $W$ of
$\pi_N^{-1}(Q')$ dominating $Q'$ has dimension $\dim N-1$. Thus $W$ is a prime divisor. By (C) the complement
$N\setminus\Sigma_\bd$ has codimension at least two, so $W\cap\Sigma_\bd$ is dense in $W$. Since $q$ is smooth
with irreducible fibres, $\widetilde W=q^{-1}(W\cap\Sigma_\bd)$ is a prime divisor of $V_\bd^s$, and its image
is dense in $Q'$. The map $\psi=\pi_N\circ q$ induces a local homomorphism
$\cO_{\B',Q'}\to\cO_{V_\bd^s,\widetilde W}$, so $\chi^*u=\psi^*\pi'^*u$ vanishes to order at least $e\ge2$ along
$\widetilde W$. Hence $d(\chi^*u)=0$ at every point of $\widetilde W$, that is,
$du_{\chi(\phi)}\circ d\chi_\phi=0$. For general $\phi\in\widetilde W$ the point $\chi(\phi)$ is a general point
of $Q$, so $du_{\chi(\phi)}\ne0$. Therefore $d\chi_\phi$ is not surjective, and
$\widetilde W\subset\mathrm{Crit}_\bd\cap V_\bd^s$.
\end{proof}
\begin{remark}
In other words, if $k[V_\bd]^{G_\bd}\ne k[\B]$ then $h|_{\Sigma_\bd}$ has a multiple fibre component over some
prime divisor of $\B$. When the general fibre of $h|_{\Sigma_\bd}$ has dimension $f\ge1$, the expected
codimension of the critical locus is $f+1\ge2$, so a divisorial critical locus is an excess phenomenon.
\end{remark}

\section{Cases in arbitrary rank}
\subsection{Balanced types} The balanced case $d_r-d_1\le1$ is essentially classical: the corresponding stratum
is open in $M$, and its general Hitchin fibre is open in a Jacobian \cite{BNR}. We include a proof for
completeness.
\begin{proposition}\label{balanced}
Let $|\bd|$ be prime to $r$ and $\bd$ balanced. Then $k[V_\bd]^{G_\bd}=k[\B]$.
\end{proposition}
\begin{proof}
We check (C) by showing that $c_\ell(\be)\ge2$ for every admissible non-balanced $\be$ with $\sum e_i=|\bd|$;
note that $c_\ell(\bd)=0$. As $e_r-e_1\ge2$, the pair $(1,r)$ contributes at least $1$. Suppose $c_\ell(\be)=1$.
If $r=2$, then $e_2-e_1$ is odd, hence at least $3$, and at most $\ell$, so $c_\ell(\be)=e_2-e_1-1\ge2$. If
$r\ge3$, every other pair contributes $0$, so $e_i-e_1\le1$ and $e_r-e_i\le1$ for $1<i<r$. Hence $e_r-e_1=2$
and $e_i=e_1+1$ for $1<i<r$, so that $|\bd|=r(e_1+1)$, a contradiction. Finally, the balanced splitting locus
in $\Pic(S_\beta)$ is open by semicontinuity and non-empty for general $\beta$ \cite{LV}, hence irreducible.
Apply Proposition \ref{crit}.
\end{proof}
\begin{remark}
In rank two, coprimality means that $\delta$ is odd; then $c_\ell=\delta-1$, and (C) holds for every admissible
type, consistently with Theorem \ref{ranktwo} (which needs no parity assumption). For the balanced type
$\delta=0$, which has even degree and lies outside Theorem \ref{finite}, the invariant ring of
$\mathrm{PGL}_2$ on $\ell+1$ matrices is larger than $k[\B]$ for $\ell\ge2$. Condition (C) also holds for some
types with distinct degrees: for $\bd=(0,1,3)$ and $\ell=3$ one has $c_3(\bd)=3$, and the admissible types
$\be\prec\bd$ are $(-1,2,3)$ and $(-1,1,4)$, with $c_3(\be)=5$ and $6$. In rank three (C) is a genuine
restriction: for $\ell=3$ it fails for $\bd=(0,1,4)$, as $\be=(-1,2,4)$ has $c_3(\be)=6<7$.
\end{remark}
\subsection{A family of types with one-dimensional splitting loci} The description of spectral line bundles
carrying a section of a given twist by points of symmetric products, and more generally of relative Hilbert
schemes of the spectral curves, is available in every rank \cite[Theorem 7.1 and Proposition 7.2]{Ra}. What is
added in this and the next subsection is the closedness or irreducibility of particular splitting strata and
its consequences for the invariant ring. For $r\ge2$ and $\ell\ge2$ put
\[\bd^{(r,\ell)}=(0,\ell-1,2\ell-1,\dots,(r-1)\ell-1),\qquad|\bd|=\ell\tbinom r2-(r-1).\]
These types are admissible with pairwise distinct entries, and $g-c_\ell(\bd)=1$ where
$g=1-r+\ell\binom r2$ (the first adjacent pair contributes $\ell-2$ to $c_\ell(\bd)$, every other adjacent pair
$\ell-1$, and every non-adjacent pair $\ell$). We assume that $|\bd|$ is prime to $r$; this holds for all odd
$r$, and for even $r$ exactly when $\ell r/2$ is even. For $\ell=2$ one gets $\bd=(0,1,3,\dots,2r-3)$ and
$|\bd|=(r-1)^2$, which is prime to $r$ for every $r$. For $r=2$ this is the case $\ell=\delta+1$ of Theorem
\ref{ranktwo}.
\begin{theorem}\label{family}
Let $\bd=\bd^{(r,\ell)}$ with $|\bd|$ prime to $r$. Then $k[V_\bd]^{G_\bd}=k[\B]$.
\end{theorem}
\begin{proof}
Let $S=S_\beta\subset\Tot\cO(\ell)$ be a smooth spectral curve, $\pi\colon S\to\PP$, so
$\pi_*\cO_S=\bigoplus_{i=0}^{r-1}\cO(-i\ell)$, and $\deg L=|\bd|+r+g-1$ for the line bundles $L$ with
$\deg\pi_*L=|\bd|$. By \cite{BNR} the fibre of $h$ over $\beta$ is $\Pic(S)$ and
$L\mapsto(\pi_*L,\pi_*(\text{mult. by }y))$; every such pair is stable, so $\pi_*L$ has an admissible type
\cite[Proposition 2.1]{Ra}.

\emph{Step 1: the fibre of $\Sigma_\bd$ over $\beta$ is a curve isomorphic to $S$.} Put $m=(r-1)\ell-1$. If
$\pi_*L\cong E_\bd$, then $h^0(L(-m))=h^0(E_\bd(-m))=1$, because only the last summand has degree $\ge m$. A
computation with $\deg L$ shows $\deg L(-m)=1$; here $L(-m)$ means $L\otimes\pi^*\cO(-m)$ and
$\deg\pi^*\cO(1)=r$. So $L(-m)\cong\cO_S(p)$ for a point $p\in S$. Conversely, let $p\in S$ and
$L=\cO_S(p)\otimes\pi^*\cO(m)$. Then $E'=\pi_*\cO_S(p)$ contains $E_0=\pi_*\cO_S$ with colength one and lies in
$E_0(\pi(p))$. Comparing the $i$-th largest degrees of the summands gives $b_{(i)}\le e_{(i)}\le b_{(i)}+1$,
where $b=(0,-\ell,\dots,-(r-1)\ell)$ and $e$ is the type of $E'$; since $\sum e=\sum b+1$, exactly one summand
is raised by one. Raising any summand but the last one produces a gap $\ell+1>\ell$, which is not admissible.
Hence $e=(0,-\ell,\dots,-(r-2)\ell,-(r-1)\ell+1)$ and $\pi_*L\cong E_\bd$. Therefore the fibre is the image of
$S$ under the injective map $p\mapsto\cO(p)\otimes\pi^*\cO(m)$ (the genus is at least one), a smooth connected
complete curve.

\emph{Step 2: there is no admissible $\be\prec\bd$.} Let $\be$ be admissible with $\sum e_i=|\bd|$ and
$\be=\bd$ or $\be\prec\bd$, and put $e_1=m_1$. Admissibility gives $e_i\le m_1+(i-1)\ell$, so
$\sum e_i\le rm_1+\ell\binom r2$, and with $\sum e_i=\ell\binom r2-(r-1)$ we get $m_1\ge-(r-1)/r$, so
$m_1\ge0$. Since $e_1\le d_1=0$, we get $e_1=0$. Then $e_2\le\ell-1=d_2$ from $e_1+e_2\le d_1+d_2$, and for
$i\ge3$ inductively $e_i\le e_{i-1}+\ell\le d_{i-1}+\ell=d_i$. Together with equal sums, $\be=\bd$.

By Step 2 condition (C) holds (vacuously), and $\Sigma_\bd$ is closed in $M$. By Step 1 the splitting locus on a
general spectral curve is irreducible. Now Proposition \ref{crit} gives $k[V_\bd]^{G_\bd}=k[\B]$.
\end{proof}
Thus the conjectured equality holds in arbitrarily high rank; for these types the map $\Sigma_\bd\to\B$ is
proper and its fibres are the spectral curves themselves, so the monodromy obstruction discussed above does not
occur.
\subsection{Splitting loci inside symmetric products} Let $\bd$ be admissible with distinct entries and
$|\bd|$ prime to $r$. Put $n(\bd)=|\bd|+r+g-1-rd_r$ and $\bd^\vee=(d_r-d_r,d_r-d_{r-1},\dots,d_r-d_1)$, so that
$n(\bd)$ is unchanged under $\bd\mapsto\bd+(1,\dots,1)$. We write $U_\bd(S)$ for the fibre of $\Sigma_\bd$ over a
smooth spectral curve $S$. Recall that $\Sigma_\bd\to\B$ is dominant for every admissible $\bd$
\cite[Theorem 1.5]{LV}.
\begin{theorem}\label{sym}
Let $\bd$ be admissible with distinct entries, $|\bd|$ prime to $r$, satisfying {\rm(C)}. If
$n(\bd)=g-c_\ell(\bd)$ or $n(\bd^\vee)=g-c_\ell(\bd)$, then $k[V_\bd]^{G_\bd}=k[\B]$.
\end{theorem}
\begin{proof}
By Verdier duality $\pi_*(\omega_S\otimes L^{-1})\cong(\pi_*L)^\vee(-2)$, so
$L\mapsto\omega_S\otimes L^{-1}\otimes\pi^*\cO(d_r+2)$ identifies $U_\bd(S)$ with $U_{\bd^\vee}(S)$. Dualising
does not change the differences $d_j-d_i$, so $\bd^\vee$ is admissible and $c_\ell(\bd^\vee)=c_\ell(\bd)$. For
$\be$ with $|\be|=|\bd|$ put $\hat\be=(d_r-e_r,\dots,d_r-e_1)$. Then $|\hat\be|=|\bd^\vee|$,
$c_\ell(\hat\be)=c_\ell(\be)$, and $\hat\be\prec\bd^\vee$ if and only if $\be\prec\bd$; hence (C) holds for
$\bd^\vee$ as well. We may therefore assume $n(\bd)=g-c_\ell(\bd)$. As in the proof of Theorem \ref{family}, if
$\pi_*L\cong E_\bd$ then $h^0(L(-d_r))=1$, since only the last summand has degree $\ge d_r$, and
$\deg L(-d_r)=n(\bd)$. So $L(-d_r)\cong\cO_S(D)$ for a unique effective divisor $D\in S^{(n)}$, $n=n(\bd)$. Thus
$U_\bd(S)$ is the bijective image of a locally closed subset $W\subset S^{(n)}$. The variety $\Sigma_\bd$ is
irreducible of codimension $c_\ell(\bd)$ in $M$ \cite[Proposition 5.1]{Ra}, and is dominant, so for general $S$
one has $\dim U_\bd(S)=g-c_\ell(\bd)=n$. Hence $W$ is open and dense in the irreducible variety $S^{(n)}$, and
$U_\bd(S)$ is irreducible. This holds for the geometric general fibre. Apply Proposition \ref{crit}.
\end{proof}
\begin{example}[Pairs of points in a fibre]\label{pairs}
Let $r=5$, $\ell=2$, $\bd=(0,2,3,5,7)$ (so $g=16$, $c_2(\bd)=15$, $g-c_2(\bd)=1$, $n(\bd)=2$,
$n(\bd^\vee)=3$, and (C) holds). Here Theorem \ref{sym} does not apply. Still, $U_\bd(S)\subset S^{(2)}$ as above,
and $\pi_*\cO_S(D)\otimes\cO(7)\cong E_\bd$ gives $h^0(\cO_S(D)(5))=13$, whereas $h^0(\cO_S(5))=12$. By
Riemann--Roch and $K_S=\pi^*\cO(6)$, the divisor $D$ then imposes only one condition on the pencil
$|\pi^*\cO(1)|=|K_S-5H|$. So $D$ is contained, as a divisor, in a fibre of $\pi$; these $D$ form a curve
$T\subset S^{(2)}$. A general spectral curve is simply branched: for $a_{r-1}=-rw^{r-1}$, $a_r=z$ and the other
coefficients zero, with $w\in H_\ell$ and $z\in H_{r\ell}$ general, the fibre polynomial $y^r-rw^{r-1}y+z$ has a
repeated root exactly at the zeros of the sections $z-(r-1)\zeta w^r$, $\zeta^{r-1}=1$; these zeros are simple
and pairwise distinct, and simple branching is an open condition. As $S$ is connected and its local
monodromies are transpositions, the monodromy of $\pi$ is the full symmetric group, which is $2$-homogeneous;
so $T$ is irreducible. As $\dim U_\bd(S)=1$, it is open and dense in $T$, hence irreducible, and Proposition
\ref{crit} gives $k[V_\bd]^{G_\bd}=k[\B]$. The same holds for the dual type $(0,2,4,5,7)$.
\end{example}
A counterexample to Conjecture \ref{conj} would require a type whose splitting locus has several components
exchanged by monodromy. The next theorem treats a situation in which one incidence condition cuts out a
divisor in $S^{(n)}$.
\begin{theorem}\label{incidence}
Let $\bd$ be admissible with distinct entries, $|\bd|$ prime to $r$, satisfying {\rm(C)}. Put $n=n(\bd)$ and
$f=g-c_\ell(\bd)$, and for an integer $k$ let $j=\ell(r-1)-2-k$ and
\[\varepsilon(k)=\sum_i(d_i-d_r+k+1)_+-\sum_{i=0}^{r-1}(k-i\ell+1)_+.\]
Assume $n=f+1$, and that there is $k$ with $j\ge\ell$, $\sum_{i=0}^{r-1}(j-i\ell+1)_+=n$ and $\varepsilon(k)=1$.
(The same with $\bd^\vee$ in place of $\bd$ also suffices.) Then $k[V_\bd]^{G_\bd}=k[\B]$.
\end{theorem}
\begin{proof}
Let $S$ be a general smooth spectral curve and $H=\pi^*\cO(1)$. Then $K_S=\cO_S((r-1)\ell-2)$ and
$h^0(\cO_S(m))=\sum_i(m-i\ell+1)_+$, because $\pi_*\cO_S=\bigoplus\cO(-i\ell)$. As in the proof of Theorem
\ref{sym}, a line bundle $L$ with $\pi_*L\cong E_\bd$ is $\cO_S(D)(d_r)$ for a unique $D\in S^{(n)}$, and
$h^0(\cO_S(D)(k))=h^0(E_\bd(k-d_r))$, so $h^0(\cO_S(D)(k))-h^0(\cO_S(k))=\varepsilon(k)=1$. Riemann--Roch gives
$h^0(\cO_S(D)(k))-h^0(\cO_S(k))=n-h^0(\cO_S(j))+h^0(\cO_S(j)(-D))$. As $h^0(\cO_S(j))=n$, we get
$h^0(\cO_S(j)(-D))=1$: there is a section $s\in H^0(\cO_S(j))$ with $D\le\mathrm{div}(s)$. Let
$\mathsf T=\{Z\in S^{(n)}:Z\le\mathrm{div}(s)\text{ for some }s\ne0\}$, the image of the incidence variety
$\{(s,D)\}\subset\mathbb P^{n-1}\times S^{(n)}$; it is closed, and $U_\bd(S)\subset\mathsf T$. The linear system
$|\cO_S(j)|$ is base point free, and for $j\ge\ell$ it separates the points of a general fibre of $\pi$ (it
contains $y$), so the morphism $S\to\mathbb P^{n-1}$ is birational onto its image, an irreducible
non-degenerate curve. By the uniform position theorem \cite{Ha}, \cite[Chapter III, \S1]{ACGH}, the monodromy
of the points of $\mathrm{div}(s)$ for general $s$ is the full symmetric group; hence it acts transitively on
subsets of size $n$, and the incidence variety is irreducible over the dense open set of reduced divisors.
Over the complement of that set the fibres are finite and the base has dimension $\le n-2$, so the incidence
variety has a unique component of dimension $n-1$, and so has $\mathsf T$. Now $U_\bd(S)$ is smooth of pure
dimension $f=n-1$ (general $S$), so it lies in this component and is open in it. Thus $U_\bd(S)$ is
irreducible. Apply Proposition \ref{crit}.
\end{proof}

\section{Rank three}\label{sec:three}
\noindent\emph{Provenance.} The arguments of this section, in particular Lemma \ref{image}, Theorem \ref{small} without condition (C),
and the proof for $d_3-d_1>\ell$ (Lemmas \ref{locus}--\ref{order}, Theorem \ref{large}), were developed with the assistance of
the AI system Claude; see the Declaration of AI assistance before the references.

In this section $r=3$ and $\bd=(d_1<d_2<d_3)$ is admissible. No assumption that $|\bd|$ is prime to $3$ is made,
and neither condition (C) nor the moduli space of pairs is used. Put
\[\Delta=d_3-d_1,\qquad s=\ell-(d_2-d_1),\qquad t=\ell-(d_3-d_2),\]
so that $0\le s,t\le\ell-1$, and $\Delta>\ell$ if and only if $s+t<\ell$.
\subsection{The image of the characteristic map}
\begin{lemma}\label{image}
Let $\beta(y)\in\B$ be a monic cubic whose discriminant has at least $t$ distinct zeros. Then
$\beta\in\chi(V_\bd)$. In particular $\chi(V_\bd)$ contains a general point of every prime divisor of $\B$, and
$\chi$ is dominant.
\end{lemma}
\begin{proof}
Choose distinct zeros $z_1,\dots,z_t$ of the discriminant, $u\in H_\ell$ such that $u(z_i)$ is a multiple root of
$\beta(z_i,\cdot)$ (possible since $t\le\ell$), and $r\in H_t$ with simple zeros at the $z_i$. Then $r$ divides
$\beta(u)$ and $\beta'(u)$. Put $a=-\beta''(u)/2$, $b=-\beta'(u)/r$, and factor $-\beta(u)/r\in H_{3\ell-t}$ as
$pc$ with $p\in H_s$ (binary forms split into linear factors). Then
\[\phi=u\cdot\mathrm{id}+\begin{pmatrix}0&p&0\\0&0&r\\c&b&a\end{pmatrix}\]
has entries of the required degrees $\ell+d_i-d_j$, and
$\det(y-\phi)=(y-u)^3-a(y-u)^2-br(y-u)-prc=\beta(y)$.

If $S_\beta$ is smooth, every zero of the discriminant has multiplicity at most $2$, so there are at least
$3\ell\ge t$ distinct zeros. The $\beta$ with $S_\beta$ singular form an irreducible divisor $\Sigma\subset\B$:
singularity at a given point of $\Tot\cO(\ell)$ imposes three independent affine conditions on $\beta$, and
these points form a surface. Hence the pairs (point, $\beta$ singular there) form an irreducible variety of
dimension $\dim\B-1$, and $\Sigma$ is its image. The set $\Sigma$ contains $y(y-g_1)(y-g_2)$ with
$g_1,g_2\in H_\ell$ general, which has only finitely many singular points; so a general member of $\Sigma$ does too,
and $\Sigma$ is a divisor. The discriminant of this curve
has $3\ell$ distinct zeros. Having at least $t$ distinct zeros is an open condition, so it
holds at a general point of $\Sigma$. Any prime divisor other than $\Sigma$ contains points with $S_\beta$
smooth.
\end{proof}
\subsection{Types with $d_3-d_1\le\ell$}
Let $S$ be a smooth spectral curve. It is trigonal of genus $g=3\ell-2$ with Maroni invariant $\ell$. For a
splitting type $\be$ put $U_\be(S)=\{L:\pi_*L\cong E_\be\}$, $u(\be)=h^1(\End E_\be)=\sum_{i<j}(e_j-e_i-1)_+$ and
$\Delta_\be=e_3-e_1$. By \cite[Theorem 1.1]{La2}, in the present case:
\begin{itemize}
\item if a gap of $\be$ is at most $1$, the closed splitting locus is irreducible of dimension $g-u(\be)$;
\item if both gaps are at least $2$ and $\Delta_\be\le\ell$, then $U_\be(S)$ is irreducible of dimension $g-u(\be)$;
\item if both gaps are at least $2$ and $\Delta_\be>\ell$, then $\dim U_\be(S)\le2\ell-\Delta_\be$.
\end{itemize}
(In Larson's notation the quantity $\frac{g+n}2+1-e_3+e_1$ equals $2\ell-\Delta_\be$, and $n=\ell$. The case
$2\ell-\Delta_\be=0$ is stated there for general curves; for any smooth $S$ the locus is then finite.)
\begin{lemma}\label{codim}
Let $\Delta\le\ell$ and let $X$ be the closure of $U_\bd(S)$ in $\Pic(S)$. Then $U_\bd(S)$ is non-empty and
irreducible, and $\dim(X\setminus U_\bd(S))\le\dim X-2$.
\end{lemma}
\begin{proof}
Here $u(\bd)=2\Delta-3$, so the expected dimension is $f=3\ell+1-2\Delta\ge\ell+1$. The other points of $X$ lie
in $U_\be(S)$ with $\be\prec\bd$. All gaps of $\be$ are at most $\ell$: if $e_{i+1}-e_i>\ell$, then the entries of
$\phi=\pi_*(y)$ from the summands of index $>i$ to those of index $\le i$ vanish for degree reasons, so
$\bigoplus_{a>i}\cO(e_a)$ is invariant and the spectral curve is reducible. Then $e_1\le d_1$ and $e_3\ge d_3$, not both equalities, so $\Delta_\be\ge\Delta+1$.
We show $\dim U_\be(S)\le f-2$.
\begin{itemize}
\item $\Delta_\be\le\ell$: $u(\be)\ge2\Delta_\be-3\ge u(\bd)+2$.
\item $\Delta_\be>\ell$ and both gaps at least $2$: $\dim U_\be(S)\le2\ell-\Delta_\be\le\ell-1\le f-2$.
\item $\Delta_\be>\ell$ and a gap at most $1$: the gaps are $\{1,\ell\}$ and $g-u(\be)=\ell-1\le f-2$.
\end{itemize}
Non-emptiness and irreducibility of $U_\bd(S)$ follow from \cite{La2}: if both gaps of $\bd$ are at least $2$ this
is the second item; if a gap is $1$, $U_\bd(S)$ is the complement, in the irreducible closed splitting locus of
dimension $f$, of the smaller loci above.
\end{proof}
\begin{theorem}\label{small}
If $\Delta\le\ell$, then $k[V_\bd]^{G_\bd}=k[\B]$.
\end{theorem}
\begin{proof}
Let $f\in k[V_\bd]^{G_\bd}$, and let $\beta$ be the geometric generic point of $\B$, with spectral curve $S$. By
Lemma \ref{image}, $\chi$ is dominant, so by generic smoothness $\chi^{-1}(\beta)$ is smooth. The map
$\chi^{-1}(\beta)\to U_\bd(S)$, sending $\phi$ to its eigen-line bundle \cite{BNR}, is a $G_\bd$-torsor: by
Grauert's theorem $\pi_*L$ is locally isomorphic to $E_\bd$ over $U_\bd(S)$. Hence $U_\bd(S)$ is smooth. Let
$\nu\colon N\to X$ be the normalisation. Then $U_\bd(S)\cong\nu^{-1}(U_\bd(S))$ is open in $N$, and by Lemma
\ref{codim} and finiteness of $\nu$ its complement has codimension at least $2$. Since $N$ is normal,
projective and irreducible, Hartogs' theorem gives $\Gamma(U_\bd(S),\cO)=\Gamma(N,\cO)=\overline{k(\B)}$.

Hence $f$ is constant on $\chi^{-1}(\beta)$. Since $f$ is defined over $k(\B)$, the constant lies in $k(\B)$,
and $f=\psi\circ\chi$ with $\psi\in k(\B)$. Write $\psi=\alpha/\beta_0$ in lowest terms; then
$f\cdot(\beta_0\circ\chi)=\alpha\circ\chi$. If $\beta_0$ were not constant, Lemma \ref{image} would give $\phi$
with $\beta_0(\chi(\phi))=0\ne\alpha(\chi(\phi))$, which is impossible. So $f\in k[\B]$.
\end{proof}
\subsection{Types with $d_3-d_1>\ell$: the splitting locus}
Now $s+t<\ell$. Let $\pi\colon S\to\PP$ be an integral spectral curve and $H=\pi^*\cO(1)$. Then $S$ is
Gorenstein, $\pi_*\cO_S=\cO\oplus\cO(-\ell)\oplus\cO(-2\ell)$, $\omega_S=\cO_S((2\ell-2)H)$ and
$p_a(S)=g=3\ell-2$. For an effective Cartier divisor $D$ and $k\in\mathbb Z$, put $j=2\ell-2-k$;
Riemann--Roch gives
\begin{equation}\label{RR}
h^0(D+kH)=h^0(kH)+\deg D-h^0(jH)+h^0(jH-D).
\end{equation}
\begin{lemma}\label{red}
Let $K$ be an algebraic closure of $k(\B)$, let $\beta\in\B(K)$ be the geometric generic point and $S=S_\beta$.
Suppose that there are a variety $\Omega$ over $K$ with $\Gamma(\Omega,\cO)=K$, a family of effective divisors
$D_w$, $w\in\Omega$, on $S$ and an integer $m$ such that $w\mapsto\cO_S(D_w+mH)$ maps $\Omega$ onto
$\{L:\pi_*L\cong E_\bd\}$. Suppose moreover that every prime divisor $Q\subset\B$ contains a dense set of points
$\beta'\in Q(k)$ for which $S_{\beta'}$ is integral and some rank-one torsion-free sheaf $L$ on $S_{\beta'}$ has
$\pi_*L\cong E_\bd$. Then
$k[V_\bd]^{G_\bd}=k[\B]$.
\end{lemma}
\begin{proof}
Let $f$ be invariant. The bundles $\pi_*\cO_S(D_w+mH)$ are all isomorphic to $E_\bd$, so by Grauert's theorem
they form a bundle on $\Omega\times\PP$ which is locally on $\Omega$ the pull-back of $E_\bd$. Multiplication by
$y$ gives local maps $\varphi\colon\Omega\supset U\to V_\bd$, unique up to $G_\bd$. Hence the functions
$f\circ\varphi$ glue to a regular function on $\Omega$, which is a constant $c\in K$. By \cite{BNR} every element
of $\chi^{-1}(\beta)$ arises from such a line bundle, so $f=c$ on $\chi^{-1}(\beta)$. Both $f$ and the fibre are
defined over $k(\B)$, so $c$ is fixed by $\mathrm{Gal}(K/k(\B))$, that is, $c\in k(\B)$. By Lemma \ref{image},
$\chi$ is dominant, and we conclude that $f=\psi\circ\chi$ with $\psi=c$.

Write $\psi=\alpha/\beta_0$ in lowest terms. If $\beta_0$ were not constant, let $Q$ be a prime component of
$\{\beta_0=0\}$; since $\alpha$ and $\beta_0$ are coprime, $\alpha$ does not vanish identically on $Q$. By hypothesis
there are $\beta'\in Q$ with $\alpha(\beta')\ne0$ and a sheaf $L$ on the integral curve $S_{\beta'}$ with
$\pi_*L\cong E_\bd$. Multiplication by $y$ gives $v\in V_\bd$ with $\chi(v)=\beta'$, contradicting
$f\cdot(\beta_0\circ\chi)=\alpha\circ\chi$.
\end{proof}
By duality ($\phi\mapsto\phi^T$ exchanges $s$ and $t$) we may assume $s\ge t\ge0$. Then
$\bd=(0,\ell-s,2\ell-s-t)$ up to a shift. Put $n=s+2t$; if $\pi_*L\cong E_\bd$ then $h^0(L-d_3H)=1$ and
$\deg(L-d_3H)=n$.
\begin{lemma}\label{locus}
Let $D$ be an effective Cartier divisor of degree $n$ on an integral spectral curve and $Z_D=\pi(D)$ its
scheme-theoretic image, so $\cO_{Z_D}\subset\pi_*\cO_D$. Then
$\pi_*\cO_S(D)\cong\cO(-d_3)\oplus\cO(d_2-d_3)\oplus\cO$ (with $d_1=0$) if and only if
$\operatorname{length}Z_D=s+t$ and $\pi_*\cO_D/\cO_{Z_D}$ is a cyclic $\cO_{\PP}$-module generated by the class of
$y$ (necessarily of length $t$).
\end{lemma}
\begin{proof}
By \eqref{RR} the isomorphism is equivalent to the equalities, for all $j$,
\begin{equation}\label{req}
h^0(jH-D)=h^0(\cO(j-s-t))+h^0(\cO(j-\ell-t))+h^0(\cO(j-2\ell)).
\end{equation}
\emph{Necessity.} At $j=\ell-1$ the right side is $\ell-s-t>0$. All sections of $(\ell-1)H$ come from $\PP$, so
$\operatorname{length}Z_D=s+t$. Take $j=\ell+t-1<2\ell$; the sections are $\alpha+\beta y$ with
$\alpha\in H_j$, $\beta\in H_{t-1}$. Since $\alpha$ surjects onto $\cO_{Z_D}(j)$, the sections vanishing on $D$
form a space of dimension $h^0(\cO(j-s-t))=\ell-s$ plus the dimension of $\{\beta:\beta y\in\cO_{Z_D}\}$. By
\eqref{req} the latter is zero. So $H_{t-1}$ injects into $\pi_*\cO_D/\cO_{Z_D}$, which has length
$n-(s+t)=t$; hence $y$ generates it.

\emph{Sufficiency.} Let $\pi_*\cO_D/\cO_{Z_D}\cong\cO_{Z'}$, generated by $y$, with
$\operatorname{length}Z'=t$. For $j<\ell$ only $\alpha$ occurs and $h^0(jH-D)=h^0(\cO(j-s-t))$. For
$\ell\le j<2\ell$, $\alpha$ surjects onto $\cO_{Z_D}(j)$ and $\alpha+\beta y$ vanishes on $D$ only if
$\beta\in H^0(I_{Z'}(j-\ell))$, which gives \eqref{req}. For $j\ge2\ell$ the sections
$\alpha+\beta y+\gamma y^2$ surject onto $H^0(\cO_D(jH))$, so $h^0(jH-D)=h^0(jH)-n$, which is \eqref{req}.
\end{proof}
Let $S$ be smooth with simple ramification, $Y=S^{(t)}\times S^{(s)}\ni(Q,D'')$, and let $V\subset Y$ be the open
set where $\pi|_Q$ and $\pi|_{D''}$ are closed immersions and
$\operatorname{Supp}Q\cap\operatorname{Supp}D''=\emptyset$. For $m\ge2$ let $\Xi_m\subset S^{(m)}$ be the
irreducible divisor of those $D$ for which $\pi|_D$ is not a closed immersion ($\Xi_m=\emptyset$ for $m\le1$).
Thus $Y\setminus V=T\cup W\cup Z$ with $T=S^{(t)}\times\Xi_s$, $W=\Xi_t\times S^{(s)}$ and $Z$ the incidence
divisor.
\begin{lemma}\label{param}
The map $(Q,D'')\mapsto D=\pi^*\pi_*Q-Q+D''$ maps $V$ onto the set of divisors $D$ described in Lemma
\ref{locus}.
\end{lemma}
\begin{proof}
Work over one point $z\in\PP$ and write $Q_z,D''_z,D_z$ for the parts over $z$.

\emph{Unramified fibre $\{p_1,p_2,p_3\}$.} If $Q_z=mp_3$ and $D''_z=ap_1$, then $D_z=(m+a)p_1+mp_2$, whose image
has length $m+a$, and the cokernel has length $m$ and is generated by $y$, since $y(p_1)\ne y(p_2)$. The case
$Q_z=0$ is clear. Conversely, a cyclic cokernel forces $D_z=ap_1+bp_2$ with $a\ge b$, because with three points
the cokernel modulo the maximal ideal has dimension at least two; so $Q_z=bp_3$ and $D''_z=(a-b)p_1$.

\emph{Ramified fibre $2u+p$.} With $Q_z\ne0$ the possibilities are $Q_z=mp$, $D''_z=\epsilon u$ with
$\epsilon\in\{0,1\}$, giving $D_z=(2m+\epsilon)u$; and $Q_z=u$, $D''_z=bp$, giving $D_z=u+(b+1)p$. Both satisfy
Lemma \ref{locus} with the right local lengths, since $y$ is a local coordinate at $u$. Conversely, if
$D_z=au+cp$ with $a\ge2$, $c\ge1$, then $\cO_D$ needs three generators over $\cO$, so the cokernel is not cyclic.
The remaining $D_z$ are $au$, $u+cp$ and $cp$, obtained from
$(Q_z,D''_z)=(\lfloor a/2\rfloor p,(a-2\lfloor a/2\rfloor)u)$, $(u,(c-1)p)$ and $(0,cp)$. The local lengths add
up to $t$ and $s$.
\end{proof}
\subsection{Divisors on symmetric products} Let $R(r)=\pi^*\pi(r)-r$. For $m\ge2$, $\Xi_m$ is the image of
$S\times S^{(m-2)}$ under $(r,D_0)\mapsto R(r)+D_0$. Let $\mathsf x$ be the class of $\{p+S^{(m-1)}\}$,
$\theta$ the pull-back of the theta class and $\mathrm{Diag}\subset S^{(m)}$ the divisor of non-reduced $D$, whose
class is $2((m+g-1)\mathsf x-\theta)$ \cite[Chapter VIII]{ACGH}. Let $\pi_m\colon S^{(m)}\to\mathbb P^m=(\PP)^{(m)}$
and let $\mathfrak D\subset\mathbb P^m$ be the discriminant hypersurface, of degree $2m-2$. Then $\pi_m(D)\in\mathfrak D$
if and only if $D\in\mathrm{Diag}\cup\Xi_m$. At a general point of $\mathrm{Diag}$, where $D=2p+\dots$ with $p$
unramified, the function $(a-b)^2$ of the two local coordinates near $p$ is a local equation of $\mathrm{Diag}$;
the multiplicity is $1$. At a general point of $\Xi_m$, where $D=p+q+\dots$ with $p\ne q$ in one unramified fibre,
$a=\pi|_{\text{near }p}$ and $b=\pi|_{\text{near }q}$ are independent coordinates and $(a-b)^2$ vanishes twice.
Hence $\pi_m^*\mathfrak D=\mathrm{Diag}+2\,\Xi_m$. A hyperplane of divisors through a fixed $z\in\PP$ pulls back to
the class $3\mathsf x$, so
\begin{equation}\label{Xicl}
\Xi_m\equiv(2m-g-2)\,\mathsf x+\theta .
\end{equation}
Let $C=\{R(r)+D_0:r\in S\}$ with $D_0$ general. Then $\mathsf x\cdot C=2$, and $\theta\cdot C=g$ because
$\cO_S(R(r)+D_0)\cong\cO_S(H+D_0-r)$. Therefore
\begin{equation}\label{XiC}
\Xi_m\cdot C=4m-g-4.
\end{equation}
\subsection{Full fibres} Let $s\ge3$ and let $\varphi\colon\PP\times S^{(s-3)}\to S^{(s)}$,
$(z,A)\mapsto\pi^*z+A$. Its image $\Xi^{(3)}\subset\Xi_s$ (divisors containing a whole fibre) has codimension two
in $S^{(s)}$. Fix a general $A=a_1+\dots+a_{s-3}$, with points in distinct unramified fibres over
$z_i=\pi(a_i)$, and let $F=\PP\times\{A\}$.
\begin{lemma}\label{conormal}
$\varphi$ is an immersion along $F$, and the restriction $M$ of its conormal bundle to $F$ is a rank-two bundle
all of whose summands have degree at most $2\ell+1-s$. Moreover $\deg\varphi^*\cO(\Xi_s)|_F=2s-3\ell$.
\end{lemma}
\begin{proof}
\emph{The cotangent bundle along $F$.} The cotangent space of $S^{(s)}$ at $D$ is $H^0(K_S|_D)$, and
$\Omega_{S^{(s)}}$ is the tautological bundle of $K_S$. Over $F\cong\PP$ the universal divisor is $\Gamma+\PP\times A$,
where $\Gamma=\{(z,p):\pi(p)=z\}\cong S$, and $\Gamma$ meets $\PP\times\{a_i\}$ at the single point $(z_i,a_i)$. The
sequence $0\to\cO_\Gamma(-\PP\times A)\to\cO_{\Gamma+\PP\times A}\to\cO_{\PP\times A}\to0$, twisted by $K_S$ and
pushed down to $F$, reads
\[0\to\pi_*K_S(-A)\to\varphi^*\Omega_{S^{(s)}}|_F\to\textstyle\bigoplus_i K_S|_{a_i}\otimes\cO_F\to0.\]
So no twist occurs. The last map is the differential of $\varphi$ dual to the directions of $A$.

\emph{The direction of $z$.} On the subbundle $\pi_*K_S(-A)$ the other component of the dual differential is the
composite $\pi_*K_S(-A)\to\pi_*K_S\xrightarrow{\ \mathrm{tr}\ }\omega_{\PP}$. It is surjective at every $z\ne z_i$,
branch points included, since $\mathrm{tr}\circ\pi^*=3$. At $z=z_i$ the fibre is unramified; a local section which
vanishes on the sheet through $a_i$ and equals $\pi^*dz$ on the two other sheets has trace $2\,dz$. Hence
$\varphi^*\Omega_{S^{(s)}}\to\Omega_{\PP\times S^{(s-3)}}$ is surjective at every point of $F$, so $\varphi$ is an
immersion along $F$, and there is an exact sequence
\[0\to M\to\pi_*K_S(-A)\xrightarrow{\ \mathrm{tr}\ }\omega_{\PP}\to0.\]
In particular $M$ has rank two.

\emph{Degrees of the summands.} Here $\pi_*K_S=\omega_{\PP}\oplus\cO(\ell-2)\oplus\cO(2\ell-2)$, and $M$ is the
subsheaf of $\ker(\mathrm{tr})=\cO(\ell-2)\oplus\cO(2\ell-2)$ of sections vanishing at the $a_i$; thus
$\deg M=3\ell-4-(s-3)$, in agreement with the exact sequence. In the representation
$\omega=(c_1y+c_2)\,dz/P_y$, where $P(z,y)=0$ is the equation of $S$, $c_1\in\cO(\ell-2)$ and
$c_2\in\cO(2\ell-2)$, the condition at $a_i$ reads $c_1(z_i)y(a_i)+c_2(z_i)=0$. A line subbundle of $M$ of degree
$>\ell-2$ has $c_1=0$, so $c_2$ vanishes at the $s-3$ points $z_i$ and its degree is at most $2\ell-2-(s-3)$.
Since $s<\ell+3$, this bound also covers the summands of degree $\le\ell-2$.

\emph{The degree of $\cO(\Xi_s)$.} One has $\cO(\Xi_s)=\det p_*\cO_{\mathcal D}\otimes\pi_s^*\cO_{\mathbb P^s}(s-1)$,
where $\mathcal D$ is the universal divisor, because the determinant of $\cO_{\pi(D)}\to\pi_*\cO_D$ vanishes simply
on $\Xi_s$. Along $F$, $\det p_*\cO_{\mathcal D}$ has degree $-3\ell-(s-3)$ and $\pi_s^*\cO_{\mathbb P^s}(1)$ has
degree $3$. This gives $2s-3\ell$, as \eqref{Xicl} also does.
\end{proof}
Let now $f$ be regular on $V$, let $e_T,e_W,e_Z\ge0$ be its pole orders along $T,W,Z$, and let
$\sigma\in H^0(Y,\cO(e_TT+e_WW+e_ZZ))$ be the section defining its divisor of zeros. It does not vanish
identically on a boundary divisor along which the pole order is positive.
\begin{lemma}\label{order}
Let $s\ge3$. Then $\sigma$ vanishes along $S^{(t)}\times\Xi^{(3)}$ to order at least $\kappa$, where
$\kappa\,(2\ell+1-s)\ge e_T(3\ell-2s)-t\,e_Z$.
\end{lemma}
\begin{proof}
Put $\Phi=\mathrm{id}\times\varphi\colon S^{(t)}\times\PP\times S^{(s-3)}\to Y$ and
$\Theta=S^{(t)}\times\Xi^{(3)}$, the image of $\Phi$. It is irreducible, and $\Phi$ is generically injective, since a
general divisor in $\Xi^{(3)}$ contains exactly one fibre. Let $\kappa$ be the order of vanishing of $\sigma$ at a
general point of $\Theta$. In local coordinates all derivatives of $\sigma$ of order $<\kappa$ vanish on a dense
subset of $\Theta$, hence on all of $\Theta$.

Let $\Omega_0$ be the open set where $\Phi$ is an immersion. Near a point of $\Omega_0$, $\Phi$ embeds a smooth germ
into $\Theta$, and by the previous paragraph $\sigma$ lies in the $\kappa$-th power of the ideal of this germ. Its
class modulo the next power is a section of $\mathrm{Sym}^\kappa N^\vee\otimes\Phi^*\mathcal L$, where $N^\vee$ is the
conormal bundle of $\Phi$ and $\mathcal L=\cO(e_TT+e_WW+e_ZZ)$. These local sections glue to a section
$j$ over $\Omega_0$, and $j\ne0$ by the choice of $\kappa$. By Lemma \ref{conormal}, $\Omega_0$ contains
$\{Q\}\times F$ for general $(Q,A)$. Such curves cover a dense subset of the source, so $j$ does not vanish
identically on a general one.

The conormal bundle of $\Phi$ along $\{Q\}\times F$ is $M$. Thus $j$ restricts to a non-zero section of
$\mathrm{Sym}^\kappa M\otimes\mathcal N$, where $\mathcal N=\Phi^*\mathcal L|_{\{Q\}\times F}$. Here $T$ contributes
$e_T(2s-3\ell)$, $Z$ contributes $t\,e_Z$, since $\pi^*z+A$ meets a given point of $Q$ for exactly one $z$, and $W$
does not meet $\{Q\}\times F$. So $\deg\mathcal N=e_T(2s-3\ell)+t\,e_Z$. All summands of $\mathrm{Sym}^\kappa M$ have
degree at most $\kappa(2\ell+1-s)$, which gives the inequality.
\end{proof}
\subsection{The theorem for $d_3-d_1>\ell$}
\begin{theorem}\label{large}
If $\Delta>\ell$, then $k[V_\bd]^{G_\bd}=k[\B]$.
\end{theorem}
\begin{proof}
We first show $\Gamma(V,\cO)=k$, with the notation above. Put $P(s)=2s^2-8\ell s-2s+6\ell^2+\ell+2$.

\emph{The divisor $T$.} Let $s\ge2$ and $e_T>0$. Take $C_T=\{(Q,R(r)+D_0):r\in S\}$ with $Q\in S^{(t)}$,
$D_0\in S^{(s-2)}$ general; these curves cover $T$, and a general one lies neither in $W$ nor in $Z$. Since $Z$
restricts on $\{Q\}\times S^{(s)}$ to $\sum_{q\in Q}\mathsf x_q$, we have $Z\cdot C_T=2t$; also $W\cdot C_T=0$. By \eqref{XiC},
$\deg\sigma|_{C_T}=e_T(4s-3\ell-2)+2t\,e_Z$. At the $s-2$ distinct points $r\in\mathrm{Supp}\,D_0$ the divisor
$R(r)+D_0$ contains a whole fibre, so by Lemma \ref{order} (not needed if $s=2$)
\[e_T(4s-3\ell-2)+2t\,e_Z\ge(s-2)\kappa\ge\frac{(s-2)\big(e_T(3\ell-2s)-t\,e_Z\big)}{2\ell+1-s}.\]
Clearing the denominator, this reads
\begin{equation}\label{Tin}
P(s)\,e_T\le t\,(4\ell-s)\,e_Z.
\end{equation}
Write $x=\ell-s\ge t+1$. Then $P(s)=2x^2+4\ell x+2x-\ell+2>0$ and $4\ell-s=3\ell+x$. Moreover
\begin{equation}\label{key}
\frac{t(4\ell-s)}{P(s)}\le\frac{(x-1)(3\ell+x)}{2x^2+4\ell x+2x-\ell+2}<\frac34,
\end{equation}
since $3P(s)-4(x-1)(3\ell+x)=2x^2+10x+9\ell+6>0$.

\emph{Conclusion.} If $t=0$, \eqref{Tin} gives $e_T=0$ and there is no other boundary divisor, so $f$ is regular
on the projective variety $Y$ (if $s\le1$ there is nothing to prove). Let $t\ge1$. Lemmas \ref{conormal} and
\ref{order} do not use $s\ge t$, so they apply to the factor $S^{(t)}$, with $s$ and $t$ exchanged. Hence, if
$e_W>0$ (so $t\ge2$), the argument above gives $P(t)\,e_W\le s(4\ell-t)\,e_Z$. Now $x'=\ell-t\ge s+1$, and the
computation \eqref{key} with $x'$ in place of $x$ gives $P(t)>0$ and $s(4\ell-t)/P(t)<3/4$. Suppose $e_Z>0$ and
take $C_Z=\{(q+A,q+B):q\in S\}$ with $A\in S^{(t-1)}$, $B\in S^{(s-1)}$ general; these curves cover $Z$, and a
general one lies neither in $T$ nor in $W$. By \eqref{Xicl}, $T\cdot C_Z=(2s-g-2)+g=2s-2$ (for $s\ge2$), and
similarly $W\cdot C_Z=2t-2$ (for $t\ge2$). The quotient map $S^t\times S^s\to Y$ is \'etale at a general point of
each diagonal $\Delta_{ij}=\{p_i=p'_j\}$, so the pull-back of $Z$ is the reduced divisor $\sum_{i,j}\Delta_{ij}$.
On the lift of $C_Z$, the diagonal of the two entries equal to $q$ contributes $\deg T_S=2-2g$, the pairs $(q,B)$
and $(A,q)$ contribute $s-1$ and $t-1$, and the others contribute $0$. So
$Z\cdot C_Z=(2-2g)+(s-1)+(t-1)=s+t+4-6\ell$. Hence
\[0\le\deg\sigma|_{C_Z}=(2s-2)e_T+(2t-2)e_W+(s+t+4-6\ell)e_Z,\]
the first term being absent if $s=1$ and the second if $t=1$. By \eqref{Tin} and \eqref{key} the right side is at
most
\[\Big(\tfrac32(s-1)+\tfrac32(t-1)+s+t+4-6\ell\Big)e_Z=\Big(\tfrac52(s+t)+1-6\ell\Big)e_Z<0,\]
as $s+t<\ell$. Hence $e_Z=0$, then $e_T=e_W=0$, and $f$ is constant.

We have shown $\Gamma(V,\cO)=k$ for every smooth spectral curve with simple ramification, in particular over
$K=\overline{k(\B)}$. By Lemmas \ref{locus} and \ref{param}, $(Q,D'')\mapsto\cO_S(\pi^*\pi_*Q-Q+D''+d_3H)$ maps $V$ onto
$\{L:\pi_*L\cong E_\bd\}$. On any integral $S_\beta$ take $t$ smooth unramified fibres with one point $q_i$ in each,
and $s$ smooth points in other fibres; then $D=\pi^*\pi_*Q-Q+D''$ satisfies Lemma \ref{locus}. Now apply Lemma
\ref{red}.
\end{proof}
Theorems \ref{small} and \ref{large} together give Theorem D. In both cases the general splitting locus is
irreducible.

\section{Rank three with a repeated degree}\label{sec:rep}
\noindent\emph{Provenance.} The reformulation in this section was drafted with the assistance of Claude; see the Declaration of
AI assistance before the references.

Conjecture \ref{conj} assumes distinct degrees. In rank three and for admissible types, a repeated degree means, up to
transposition $\phi\mapsto\phi^T$ and a shift, $\bd=(0,0,a)$ with $1\le a\le\ell$ (the case $a=0$ is excluded: there
the invariant ring is larger than $k[\B]$ for $\ell=2$, see Section \ref{sec:comp}).
\begin{proposition}
For $a=1$ one has $k[V_\bd]^{G_\bd}=k[\B]$.
\end{proposition}
\begin{proof}
The type $(0,0,1)$ is balanced and $|\bd|=1$ is prime to $3$; apply Proposition \ref{balanced}.
\end{proof}
Let $S$ be a smooth spectral curve over $K=\overline{k(\B)}$, $g=3\ell-2$, $H=\pi^*\cO(1)$, and put
\[n=3\ell-2a,\qquad m=2\ell-a-1,\qquad\Theta=\{D\in S^{(n)}:h^0(mH-D)>0\}.\]
Since $h^0(mH)=n$, $\Theta$ is the degeneracy divisor of $H^0(mH)\otimes\cO\to(mH)^{[n]}$, where $(mH)^{[n]}$ is the
tautological bundle on $S^{(n)}$.
\begin{theorem}\label{rep}
Let $\bd=(0,0,a)$ with $1\le a\le\ell$. Then $\{L:\pi_*L\cong E_\bd\}\cong S^{(n)}\setminus\Theta$, via
$D\mapsto\cO_S(D+aH)$, and $\Theta\equiv\theta-a\,\mathsf x$. Moreover $k[V_\bd]^{G_\bd}=k[\B]$ if and only if
$h^0(S^{(n)},\cO(k\Theta))=1$ for all $k\ge1$.
\end{theorem}
\begin{proof}
\emph{The splitting locus.} If $\pi_*L\cong E_\bd$ then $h^0(L-aH)=1$ and $\deg(L-aH)=n$, so $L=\cO(D+aH)$ for a
unique $D\in S^{(n)}$. Put $\omega_S=\cO_S((2\ell-2)H)$. By duality $\pi_*(\omega_S\otimes L^{-1})\cong(\pi_*L)^\vee(-2)$, so
$\pi_*L\cong E_\bd$ if and only if $\pi_*\cO_S(-D)\cong\cO(a-2\ell)^2\oplus\cO(-2\ell)$. This implies $h^0(mH-D)=0$.
Conversely, let $h^0(mH-D)=0$ and $\pi_*\cO_S(-D)=\bigoplus\cO(-c_i)$, $c_1\le c_2\le c_3$. Then $c_i\ge m+1=2\ell-a$.
As $\pi_*\cO_S(-D)$ is a full-rank subsheaf of $\cO\oplus\cO(-\ell)\oplus\cO(-2\ell)$, $c_3\ge2\ell$. Since
$\sum c_i=3\ell+n=2(2\ell-a)+2\ell$, all these inequalities are equalities. So the map $S^{(n)}\setminus\Theta\to\Pic(S)$ is a
bijective morphism onto $U_\bd(S)$, which is smooth (torsor argument of Theorem \ref{small}); in characteristic zero it
is an isomorphism. The class is $c_1((mH)^{[n]})=(3m-g-n+1)\mathsf x+\theta=\theta-a\mathsf x$ \cite[Chapter VIII]{ACGH}.

\emph{$\Leftarrow$.} Apply Lemma \ref{red} with $\Omega=S^{(n)}\setminus\Theta$, $D_w=w$, $m=a$. Its last hypothesis holds by
Lemma \ref{image}: $\chi(V_\bd)$ contains a general point $\beta'$ of every prime divisor of $\B$. Here $s=\ell$ and
$t=\ell-a$, the matrix entries have degrees $\ell+d_i-d_j$, and the proof of that lemma uses only $t\le\ell$ and the
factorisation of binary forms. As the non-integral spectral curves have codimension at least $2$, $S_{\beta'}$ is
integral, and an element of $\chi^{-1}(\beta')$ makes $E_\bd$ the direct image of a rank-one torsion-free sheaf.
The functions on $\Omega$ are $\bigcup_kH^0(\cO(k\Theta))$,
because $S^{(n)}$ is normal.

\emph{$\Rightarrow$.} Let $g$ be a non-constant regular function on $\Omega$. It is defined over a finite Galois extension
$K'$ of $k(\B)$; its Galois conjugates have elementary symmetric functions $e_j$ which are regular on the generic fibre
$X_\eta=\chi^{-1}(\eta)$ over $k(\B)$. If all $e_j$ were constants, $g$ would be integral over $K$, hence constant,
since $K$ is algebraically closed and $X_K$ is connected. So some $e=e_j$ is a non-constant $G_\bd$-invariant function on
$X_\eta$, and it spreads out: $e$ is regular on $V_\bd\setminus\{h\circ\chi=0\}$ for some $0\ne h\in k[\B]$. Hence
$(h\circ\chi)^Ne\in k[V_\bd]^{G_\bd}=k[\B]$ for large $N$, so $e\in k(\B)$, a constant; a contradiction.
\end{proof}
\begin{remark}
For $a=1$ the proposition above shows that $h^0(k\Theta)=1$. For $a\ge2$ we do not know whether it holds. Using the computer (ancillary file \texttt{verify\_invariants.py}, Section~\ref{sec:comp}) we found that $k[V_\bd]^{G_\bd}_w=k[\B]_w$ for $\bd=(0,0,a)$ in the following cases: $a=1$ with $\ell=1$ ($w\le6$) and $\ell=2$ ($w\le5$); $a=2$ with $\ell=2$ ($w\le5$) and $\ell=3$ ($w\le4$); $a=3$ with $\ell=3$ ($w\le5$) and $\ell=4$ ($w\le4$); $a=4$ with $\ell=4$ ($w\le4$) and $\ell=5$ ($w\le3$); $a=5$ with $\ell=5$ ($w\le3$). This is evidence only: an element of $H^0(k\Theta)$ beyond the constants would give an extra invariant in a degree which grows with $k$, and the range above is small. The method of Theorem \ref{large} does not
apply: sections of $\cO(k\Theta)$ must vanish on the full-fibre locus to order about $k$, but no family of curves covering
$\Theta$ with suitable degrees is known. In particular Conjecture \ref{conj} is not claimed for repeated degrees.
\end{remark}

\section{Computations}\label{sec:comp}
The results of this section are computer-assisted; the programs are provided as ancillary files.
\subsection{Types covered by the theorems} Using the computer, we listed all admissible types with
$3\le r\le5$, $\ell\in\{2,3\}$, distinct degrees, $d_1=0$ and $|\bd|$ prime to $r$ ($100$ types). Of these, $22$
satisfy the hypotheses of Theorem \ref{sym}; they include $(0,1,2,4)$, $(0,2,3,4)$, $(0,1,2,4,6)$ and
$(0,2,4,5,6)$ for $\ell=2$, and $(0,1,3)$, $(0,2,3)$ for $\ell=3$, and among them the general fibre has dimension
up to $6$. Six of the $22$ have rank three and are also covered by Theorem D. For $4$ further types, namely
$(0,1,4)$, $(0,3,4)$, $(0,1,4,7,10)$ and $(0,3,6,9,10)$ with $\ell=3$, the numerical condition $n=g-c_\ell$ holds
(for $\bd$ or $\bd^\vee$) but (C) fails. Dominance follows from \cite[Theorem 1.5]{LV}; we also checked it by the
Jacobian criterion for $r\le4$. For $r=3$, $\ell\le8$, and $r=4$, $\ell\le4$, Theorem \ref{incidence} applies to
ten types (up to the duality $\bd\leftrightarrow\bd^\vee$) which satisfy (C) and are not covered by Theorem
\ref{sym}. Eight of them have rank three, namely $(0,2,5)$ with $\ell=5,6,7,8$, $(0,2,6)$ with $\ell=6,7,8$ and
$(0,2,8)$ with $\ell=8$, and are also covered by Theorem D. The other two are $(0,1,2,4)$ with $\ell=3,4$; for
$\ell=3$ the general fibre has dimension $8$. In the same range there is one further type, up to duality, for
which all the hypotheses of the theorem hold except (C), namely $(0,2,3,6)$ with $\ell=3$; its general splitting
locus is irreducible by the argument above, but we cannot conclude.
\subsection{A test for critical divisors} Use as coordinates on $\B$ the values $a_j(x_0)$,
$x_0=0,\dots,j\ell$, $1\le j\le r$, of the coefficients of the characteristic polynomial, and let $J(\phi)$ be the
Jacobian matrix of $\chi$ in these coordinates. By the Faddeev--Leverrier recursion,
\[\frac{\partial a_j(x_0)}{\partial\phi_{ab,m}}=-\big(A_{j-1}(x_0)\big)_{ba}x_0^m,\quad A_0=I,\quad
A_n=\Phi_0A_{n-1}+\alpha_nI,\quad\alpha_n=-\tfrac1n\operatorname{tr}(\Phi_0A_{n-1}),\]
where $\Phi_0=\phi(x_0)$ and $\phi_{ab,m}$ is the coefficient of $x^m$ in the entry $\phi_{ab}$. Choose a line
$\phi(t)=\phi_0+t\phi_1$ over $\mathbb F_p$, $p=2^{31}-1$, and three matrices $R_i$ of size
$\dim V_\bd\times\dim\B$, all at random, and let $\gamma(t)$ be the greatest common divisor of the polynomials
$\det(J(\phi(t))R_i)$.
\begin{lemma}\label{test}
Suppose that $\det(J(\phi_1)R_i)\ne0$ for some $i$ and that $\gamma$ is constant. Then $\mathrm{Crit}_\bd$ has no
component of codimension one.
\end{lemma}
\begin{proof}
The values $a_j(x_0)$ are polynomials in $\phi$ with integer coefficients, so the entries of $J$ lie in
$\mathbb Z[V_\bd]$; the recursion above computes them modulo $p$ because $p>r$. Over a field of characteristic zero
these coordinates on $\B$ differ from the coefficients by an invertible Vandermonde matrix, so
$\mathrm{Crit}_\bd$ is the locus where $J$ has rank less than $\dim\B$. Suppose that $\mathrm{Crit}_\bd$ has a
component of codimension one, and let $F\in\mathbb Z[V_\bd]$ be a primitive polynomial defining the union of this
divisor and its Galois conjugates. It is homogeneous of positive degree, because $\mathrm{Crit}_\bd$ is stable
under scaling. It divides every maximal minor of $J$, over $\mathbb Q$ and hence, by Gauss's lemma, over
$\mathbb Z$. By the Cauchy--Binet formula its reduction $\bar F$, which is non-zero and homogeneous of the same
degree, divides $\det(J(\phi)R_i)$ for all $i$. Since $\det(J(\phi_1)R_i)\ne0$ for some $i$, we have
$\bar F(\phi_1)\ne0$. Thus $\bar F(\phi_0+t\phi_1)$ has degree $\deg F>0$ and divides $\gamma$, a contradiction.
\end{proof}
The unstable locus may itself contain critical divisors. For $1<f\le r$ the subbundle
$\bigoplus_{i\ge f}\cO(d_i)$ is $\phi$-invariant if and only if all coefficients of the $\phi_{ab}$ with
$a<f\le b$ vanish, and it is then destabilising. When this is a single coefficient, it cuts out a coordinate
hyperplane contained in $V_\bd\setminus V_\bd^s$, and we remove from $\gamma$ the powers of the corresponding
linear form in $t$.
\begin{proposition}[computer-assisted]\label{crittest}
Consider all admissible types with distinct entries, $d_1=0$ and $|\bd|$ prime to $r$, with $r=3$, $\ell\le8$, or
$r=4$, $\ell\le4$, or $r=5$, $\ell\le3$ ($\ell\ge2$); there are $256$ such types. For $118$ of them $\gamma$ is
constant and Lemma \ref{test} applies, so $\mathrm{Crit}_\bd$ contains no divisor. Of these, $62$ satisfy (C), and
for them $k[V_\bd]^{G_\bd}=k[\B]$ by Theorem \ref{critdiv}.
\end{proposition}
\begin{center}\small\begin{tabular}{l*{12}{r}}\toprule
$r$&3&3&3&3&3&3&3&4&4&4&5&5\\ $\ell$&2&3&4&5&6&7&8&2&3&4&2&3\\ \midrule
types&2&6&10&16&24&32&42&4&12&32&12&64\\ (C) holds&2&4&6&8&12&16&20&4&4&12&8&16\\
(C), $\gamma$ constant&0&2&4&6&10&14&18&0&2&4&0&2\\ \bottomrule\end{tabular}\end{center}
\begin{remark}
For the remaining $138$ types, $\gamma$ is a product of powers of the linear forms defining the unstable
hyperplanes. This is strong evidence, but not a proof, that $\mathrm{Crit}_\bd\cap V_\bd^s$ contains no divisor;
$50$ of these types satisfy (C). For these $50$ types we repeated the test with $p=10^9+7$ and independent random
lines, with the same outcome. In rank three, Theorem D covers all types. In ranks four and five, Proposition
\ref{crittest} proves the conjecture for two types, up to the duality $\bd\leftrightarrow\bd^\vee$, which are not
covered by Proposition \ref{balanced}, Theorems \ref{family}, \ref{sym} and \ref{incidence} or Example
\ref{pairs}: $(0,2,3,6)$ with $\ell=4$ and $(0,1,2,3,5)$ with $\ell=3$. For $(0,1,3,6,8)$ and $(0,3,5,8,11)$ with
$\ell=3$, which also satisfy (C), the test gives only evidence. The test says nothing about the conjecture when
(C) fails. The program is provided as the ancillary file \texttt{critical\_test.py}, and its complete output,
obtained with fixed random seeds, as \texttt{critical\_test\_log.txt}.
\end{remark}
\subsection{Invariants of low degree} Grade $k[V_\bd]$ by degree and give $H^0(\cO(j\ell))$ degree $j$ in $k[\B]$.
Since $G_\bd$ is connected, its invariants of degree $w$ are the common kernel of the Lie algebra action. In this
subsection no coprimality is assumed.
\begin{proposition}[computer-assisted]\label{low}
For the following $(\bd,\ell)$ and all $1\le w\le w_{\max}$ one has $k[V_\bd]^{G_\bd}_w=k[\B]_w$.
\end{proposition}
\begin{center}\small\begin{tabular}{llrl}\toprule
$\bd$&$\ell$&$w_{\max}$&$\dim k[\B]_w$, $w=1,\dots,w_{\max}$\\ \midrule
$(0,1,4)$&3&7&4, 17, 58, 173, 478, 1228, 2958\\ $(0,1,5)$&4&5&5, 24, 93, 315, 978\\
$(0,2,6)$&4&5&5, 24, 93, 315, 978\\ $(0,0,3)$&3&5&4, 17, 58, 173, 478\\ $(0,3,3)$&3&5&4, 17, 58, 173, 478\\
$(0,1,3,4)$&3&4&4, 17, 58, 186\\ $(0,1,4,5)$&3&3&4, 17, 58\\ \bottomrule\end{tabular}\end{center}
\begin{proof}
Dominance of the characteristic map follows from \cite[Theorem 1.5]{LV}; as an independent check, its Jacobian at
a random point has full rank $\dim\B$ modulo $p=32003$. Hence the characteristic coefficients are algebraically
independent on $V_\bd$ and $\dim k[V_\bd]^{G_\bd}_w\ge\dim k[\B]_w$. The maximal torus of $G_\bd$ reduces the
computation to monomials of weight zero, on which the root spaces of the Lie algebra act by integer matrices;
reduction modulo $p$ cannot increase their rank, so the kernel over $\mathbb F_p$ bounds the dimension in
characteristic zero from above. In every listed case it equals $\dim k[\B]_w$. The program is provided as the
ancillary file \texttt{verify\_invariants.py}.
\end{proof}
The same computation confirms the equality in low degrees for $(0,2,5)$ and $(0,3,5)$ with $\ell=4$ ($w\le4$),
for $(0,2,6)$ with $\ell=5$, $(0,2,7)$ with $\ell=6$, $(0,3,6)$ with $\ell=5$ and $(0,3,7)$, $(0,4,7)$ with
$\ell=6$ ($w\le3$), and for $(0,1,7)$ with $\ell=6$ ($w\le5$, dimensions $7,41,194,798,2970$). These rank-three
types are covered by Theorem D, so this is a consistency check.

It also gives $k[V_\bd]^{G_\bd}_w=k[\B]_w$ for $w\le w_{\max}$ in the following further cases, written as
$(\bd,\ell;w_{\max})$. Distinct degrees whose sum is not prime to the rank: $(012,1;6)$, $(012,2;5)$,
$(024,2;5)$, $(0123,2;4)$. Repeated degrees with sum prime to the rank: $(0012,1;5)$, $(0012,2;4)$,
$(00112,1;4)$, $(002,2;5)$, $(0113,2;4)$, $(004,4;3)$, $(0001,1;4)$. Repeated degrees with sum not prime to the
rank: $(0011,1;4)$, $(0011,2;3)$, $(0022,2;3)$. (Here $012$ stands for $(0,1,2)$, and so on.) On the other hand,
the equality fails for $(0,0)$ and $(0,0,0)$ with $\ell=2$. As a consistency check, the same program confirms the
equality in low degrees for ten types which are covered by the theorems above. As a control, for $\bd=(0,0)$,
$\ell=2$ it finds $12$ and $29$ invariants in degrees $2,3$, against $11$ and $25$ in $k[\B]$.

In higher rank the computations do not prove the conjecture: by Proposition \ref{crit}, for types satisfying (C)
an extra invariant, if any, is integral over $k[\B]$ and would appear in a degree that grows with the degree of
the Stein factorisation, which the computed range does not control. The types $(0,1,3)$ and $(0,1,3,5)$ with
$\ell=2$ have no admissible $\be\prec\bd$, so $\Sigma_\bd\to\B$ is proper and its general fibre is a complete
curve; for $(0,1,3,5)$ the conjecture is exactly the connectedness of that curve, and Theorem \ref{family} proves
it (the curve is the spectral curve itself). Other types of rank four, for example $(0,1,3,5)$ with $\ell=3$,
remain open.

\section{Summary and open questions}
\begin{center}\small\begin{tabular}{lll}\toprule
&Rank 2 ($\ell\ge\delta>0$)&Rank 3 (distinct $d_i$, $\Delta_{13}\le\ell+1$)\\ \midrule
$\dim H^0(\End E(\ell))$&$4\ell+4$&$9\ell+9$\\ $\dim\Aut(E)/\Gm$&$\delta+2$&$2\Delta_{13}+5$\\
$\dim$ (stable locus)/group&$4\ell+2-\delta$&$9\ell+4-2\Delta_{13}$ (coprime degree)\\
$\dim$ Hitchin base&$3\ell+2$&$6\ell+3$\\ $\dim$ general Hitchin fibre&$\ell-\delta$&$3\ell+1-2\Delta_{13}$\\
invariant ring&$k[\tau,\Delta]$ (Theorem \ref{ranktwo})&$k[\B]$ (Theorem D)\\ \bottomrule\end{tabular}\end{center}
The dimension formulas in the rank-three column assume $\Delta_{13}\le\ell+1$; the statement on the invariant ring
does not. For admissible types the general fibre dimension is that of the splitting locus of a general smooth spectral
curve \cite{LV,No}.

\emph{Open questions.} Does Conjecture \ref{conj} hold in rank at least four? Can the use of full fibres in Lemma
\ref{order} be extended to higher rank? Is the hypothesis that the degrees be distinct necessary? (In rank three, Section \ref{sec:rep} reduces a repeated degree to a
statement about one divisor on a symmetric product.) The failures
of the equality that we know have all $d_i$ equal, and the computations of Section \ref{sec:comp} are compatible
with the equality for other types with repeated degrees. Can divisorial critical points of $h|_{\Sigma_\bd}$ be
excluded in general (Theorem \ref{critdiv})? In rank at least four, is the splitting locus of a general spectral
curve connected whenever the degrees are distinct, is $k[V_\bd]^{G_\bd}$ finitely generated when (C) fails, and
can coprimality be removed? Do the quotients for $\ell>\delta+1$ or in higher rank admit a description by
non-reductive GIT \cite{BDHK}?

\section*{Declaration of AI assistance}
The author used the AI system Claude (Anthropic), through its chat interface, during the preparation of this paper, between
December 2026 and January 2027. The use was substantial and concerned both the mathematics and the text:
\begin{itemize}
\item \emph{Mathematical content.} Claude reviewed earlier versions of the manuscript and pointed out errors and
unnecessary hypotheses. It proposed the strategy and drafted the arguments for the results of Section \ref{sec:three}
for types with $d_3-d_1\le\ell$ (including the removal of the conditions on $\deg E$ and on (C)) and with $d_3-d_1>\ell$
(the parametrisation of the splitting locus by symmetric products, the intersection numbers of Section 6.4, and the full-fibre
argument of Lemmas \ref{conormal} and \ref{order} with Theorem \ref{large}), and it drafted the reformulation of Section \ref{sec:rep}.
The author supplied the initial formulation of the problem, the earlier arguments on which these results build, and the
direction of the work, and reformulated and edited the arguments in the final version.
\item \emph{Computations.} Claude suggested numerical tests and wrote independent programs used to cross-check the
statements on invariants of low degree and the inequalities used in Section \ref{sec:three}. These checks can only detect
inconsistencies; they are not part of any proof.
\item \emph{Writing.} Claude assisted with the organisation of the text, with the typesetting in \LaTeX, and with the
preparation of earlier versions of the manuscript.
\end{itemize}
Claude also reviewed its own arguments; such reviews are not independent verification. The author has read the paper and
takes full responsibility for its content, including any errors that remain. An AI system cannot be an author, and Claude is not
listed as one.


\begin{thebibliography}{BDHK}
\bibitem[ACGH]{ACGH} E. Arbarello, M. Cornalba, P. A. Griffiths and J. Harris, \emph{Geometry of algebraic
curves}, Vol. I, Springer, 1985.
\bibitem[BDHK]{BDHK} G. B\'erczi, B. Doran, T. Hawes and F. Kirwan, Geometric invariant theory for graded
unipotent groups and applications, J. Topol. 11 (2018), 826--855.
\bibitem[Be]{Be} A. Beauville, Jacobiennes des courbes spectrales et syst\`emes hamiltoniens compl\`etement
int\'egrables, Acta Math. 164 (1990), 211--235.
\bibitem[BHK]{BHK} G. B\'erczi, V. Hoskins and F. Kirwan, Stratifying quotient stacks and moduli stacks, in
\emph{Geometry of moduli}, Abel Symp. 14, Springer, 2018, 1--33.
\bibitem[BNR]{BNR} A. Beauville, M. S. Narasimhan and S. Ramanan, Spectral curves and the generalised theta
divisor, J. Reine Angew. Math. 398 (1989), 169--179.
\bibitem[Ha]{Ha} J. Harris, Galois groups of enumerative problems, Duke Math. J. 46 (1979), 685--724.
\bibitem[Ham]{Ham} E. Hamilton, Three instability stratifications of the stack of Higgs bundles on a smooth
projective curve, preprint, arXiv:1911.13194.
\bibitem[Hit92]{Hit92} N. J. Hitchin, Lie groups and Teichm\"uller space, Topology 31 (1992), 449--473.
\bibitem[IKY]{IKY} R. Inoue, Y. Konishi and T. Yamazaki, Jacobian variety and integrable system---after Mumford,
Beauville and Vanhaecke, J. Geom. Phys. 57 (2007), 815--831.
\bibitem[La]{La} H. K. Larson, A refined Brill--Noether theory over Hurwitz spaces, Invent. Math. 224 (2021),
767--790.
\bibitem[La2]{La2} H. K. Larson, Refined Brill--Noether theory for all trigonal curves, Eur. J. Math. 7 (2021),
1524--1536.
\bibitem[LV]{LV} H. Larson and S. Vemulapalli, Brill--Noether theory of smooth curves in the plane and on
Hirzebruch surfaces, preprint, arXiv:2408.12678, 2024.
\bibitem[Mu]{Mu} D. Mumford, \emph{Tata lectures on theta II}, Birkh\"auser, 1984.
\bibitem[Na]{Na} M. Nagata, On the purity of branch loci in regular local rings, Illinois J. Math. 3 (1959),
328--333.
\bibitem[Ni]{Ni} N. Nitsure, Moduli space of semistable pairs on a curve, Proc. London Math. Soc. (3) 62
(1991), 275--300.
\bibitem[No]{No} C. Nollau, Towards Brill--Noether theory for spectral curves, preprint, arXiv:2408.11404, 2024.
\bibitem[Ra]{Ra} S. Rayan, The Hitchin fibration for twisted Higgs bundles over the projective line, preprint,
arXiv:2612.14024, 2026.
\bibitem[Ra11]{Ra11} S. Rayan, \emph{Geometry of co-Higgs bundles}, D.Phil. thesis, University of Oxford, 2011.
\bibitem[Ra13]{Ra13} S. Rayan, Co-Higgs bundles on $\mathbb P^1$, New York J. Math. 19 (2013), 925--945.
\bibitem[RS]{RS} S. Rayan and E. Sundbo, Twisted argyle quivers and Higgs bundles, Bull. Sci. Math. 146 (2018),
1--32.
\bibitem[Va]{Va} P. Vanhaecke, \emph{Integrable systems in the realm of algebraic geometry}, Lecture Notes in
Math. 1638, Springer, 1996.
\bibitem[Wo]{Wo} M. M. Wood, Parametrization of ideal classes in rings associated to binary forms, J. Reine
Angew. Math. 689 (2014), 169--199.
\bibitem[Za]{Za} O. Zariski, On the purity of the branch locus of algebraic functions, Proc. Nat. Acad. Sci.
U.S.A. 44 (1958), 791--796.
\end{thebibliography}
\end{document}